\documentclass[pdflatex,sn-mathphys-num]{sn-jnl}

\usepackage{graphicx}%
\usepackage{multirow}%
\usepackage{amsmath,amssymb,amsfonts}%
\usepackage{amsthm}%
\usepackage{mathrsfs}%
\usepackage[title]{appendix}%
\usepackage{xcolor}%
\usepackage{textcomp}%
\usepackage{manyfoot}%
\usepackage{booktabs}%
\usepackage{algorithm}%
\usepackage{algorithmicx}%
\usepackage{algpseudocode}%
\usepackage{listings}%
\usepackage[english]{babel}
\usepackage{amscd}
\usepackage{amsmath,amsthm,amssymb,amsfonts}
\usepackage{mathtools}
\usepackage{euler}
\usepackage{MnSymbol}
\usepackage{tikz-cd}
\usepackage{enumitem}
\usepackage{hyperref}
\usepackage{comment}

\theoremstyle{thmstyleone}%
\newtheorem{theorem}{Theorem}

\newtheorem{proposition}[theorem]{Proposition}

\newtheorem{lemma}[theorem]{Lemma}
\newtheorem{remark}[theorem]{Remark}

\def\AA{\mathbb{A}}

\def\EE{\mathbb{E}}

\def\I{\mathcal{I}}
\def\J{\mathcal{J}}
\def\KK{\mathbb{K}}

\def\mf{\mathfrak{m}}
\def\LL{\mathbb{L}}
\def\NN{\mathbb{N}}

\def\O{\mathcal{O}}
\def\PP{\mathbb{P}}
\def\sU{\mathscr{U}}

\def\V{\mathcal{V}}

\DeclareMathOperator*{\Ass}{Ass}

\DeclareMathOperator*{\HF}{HF}

\DeclareMathOperator*{\indeg}{indeg}
\DeclareMathOperator*{\Proj}{Proj}
\DeclareMathOperator*{\rk}{rank}
\DeclareMathOperator*{\reg}{reg}

\DeclareMathOperator*{\sat}{sat}

\DeclareMathOperator*{\Spec}{Spec}
\DeclareMathOperator*{\Tor}{Tor}

\begin{document}

\author{Xin Hong$^1$}
\author{Yi-Song Huang$^1$}
\author{Manolis C. Tsakiris$^{1}$}

\title{Order-tight bounds for the Castelnuovo-Mumford regularity of subspace arrangements}

\abstract{Let $X$ be the union of $k$ general linear spaces in $\PP^n$ of pure codimension $c$, where $n\ge2$ and $1\le c\le n$.  We prove that the Castelnuovo-Mumford regularity of the vanishing ideal of $X$ grows on the same order as $\sqrt[c]{k}$.}

\pacs[MSC Classification]{13D02,14N20,14B15}

\maketitle
\begingroup
\hypersetup{linkcolor=black}
\tableofcontents
\endgroup

\long\def\thefootnote{} 
\footnotetext{\noindent $^1$ Academy of Mathematics and Systems Science, Chinese Academy of Sciences, No. 55 Zhongguancun East Road, Beijing, 100190, China.}
\footnotetext{\noindent Emails: \texttt{hongxin@amss.ac.cn}, \texttt{huangyisong@amss.ac.cn}, \texttt{manolis@amss.ac.cn}}
\footnotetext{\noindent Work supported by the National Key R\&D Program of China under Grant No. 2023YFA1009402.}
\footnotetext{\noindent No AI tools have been used for the generation of the content of this manuscript.}
\long\def\thefootnote{\arabic{footnote}} 

\keywords{Castelnuovo-Mumford regularity, Hilbert functions, subspace arrangements, flat degenerations}




\section{Introduction}\label{section:Introduction}
In their classical masterpiece \cite{hartshorne1982droites}, Hartshorne and Hirschowitz described the Hilbert function of the union of $k$ general lines in $\PP^n$.
Since then, understanding the Hilbert function of the union $X$ of $k$ higher dimensional general linear spaces has been largely open (\cite{aladpoosh2021hartshorne}, \cite{carlini2010bipolynomial}). Besides its own intrinsic interest, an important intermediate step in this direction is the study of the Castelnuovo-Mumford regularity of the vanishing ideal $I_X$ of such a union $X$. Recently, Conca and the last author proved in \cite{ConcaTsakiris2026} that $\reg(I_X) \le k - \lfloor \frac{k}{2n-1} \rfloor$ for general subspaces of codimension at least $2$, improving the classical bound $\reg(I_X) \le k$ of Derksen and Sidman \cite{derksen2002sharp}.
Yet, numerical calculations in small examples have been suggesting that the regularity grows sublinearly with respect to $k$. In this manuscript we settle this question by proving the following theorem.

\begin{theorem} \label{thm:main}
Let $X$ be the reduced union of $k$ general linear spaces in $\PP^n$ of pure codimension $c$, where $n\ge2$ and $1\le c\le n$. Let $j_1$ be the largest integer such that $\binom{j_1+c-1}{c} \le k$ and $j_2$ the smallest integer such that $k \le \binom{j_2+c-1}{c}$. Then 
\[
j_1 \le \reg(I_X) \le \binom{n+c-3}{c-1} \, j_2.
\]
\end{theorem}

As $0 \le j_2 - j_1 \le 1$, Theorem \ref{thm:main} implies that $\reg(I_X)$ grows in order according to the $c$th root $\sqrt[c]{k}$ of the number $k$ of subspaces; indeed, one can directly infer that 
$$ \sqrt[c]{k} - c \le \reg(I_X) \le \binom{n+c-3}{c-1} ( c \sqrt[c]{k} +1).$$


Remarkably, besides its mathematical significance, Theorem \ref{thm:main} has important implications for the machine learning problem \emph{Generalized Principal Component Analysis} \cite{GPCA}, also known as \emph{Subspace Clustering} \cite{SubspaceClustering}. There, one is given a finite set of \emph{data points} $\mathfrak{X}$ sampled from a union $X$ of $k$ linear spaces and is asked to cluster the points according to their subspace membership. Among a variety of methods, \emph{Algebraic Subspace Clustering} \cite{GPCA,tsakiris2017filtrated} attacks this problem by attempting to extract generators for the vanishing ideal $I_X$ from the vanishing ideal $I_{\mathfrak{X}}$ of the given points. For more than twenty years, existing algorithms have been relying on the Derksen-Sidman regularity bound to compute vanishing polynomials up to degree $k$, thus requiring an approximate order of $n^k$ data points, which for many applications is practically prohibitive. The consequence of Theorem \ref{thm:main}, is that this number may now be reduced to $n^{\! \! \sqrt[c]{k}}$. 

Several devices underpin the proof of Theorem \ref{thm:main}, of which we mention the most important. First, a flat degeneration is used, which generalizes the one that appeared in \cite{ConcaTsakiris2026}. Contrary though to \cite{ConcaTsakiris2026} or earlier works such as \cite{hartshorne1982droites, aladpoosh2021hartshorne}, proving flatness of the family is non-trivial. This is interesting in its own right, and we give two different proofs, each coming from establishing a stronger insight. The first proof (\S \ref{subsubsection:flat-family-first-proof}) reveals that the product ideal associated to the subspace arrangement defined by any fiber of the family always has the same Betti numbers (which implies that the Hilbert polynomial is the same). This is achieved by showing that certain polymatroidal rank functions of these subspace arrangements coincide, and then invoking results from \cite{ConcaTsakiris2022}. The second proof (\S \ref{subsubsection:flat-family-second-proof}) establishes flatness on the ring theoretic level (which implies flatness on the scheme-theoretic level). This is accomplished by describing a primary decomposition of a parametric ideal $J_{\xi,t}$, which is the product of ideals of linear forms over a $1$-dimensional polynomial ring $\EE[t]$. The proof adopts the lines of the beautiful arguments of \cite{ConcaHerzog2003} for the analogous statement over a field $\EE$, though requiring further effort due to the presence of the parameter $t$. Next, the classical \emph{d'Horace method} \cite{hartshorne1982droites} is recursively applied to bound the regularity of the special fiber; this we perform purely algebraically (\S \ref{subsection:BoundingTracesResiduals}). The challenge here is to bound the regularity of successive traces of residuals of the special fiber; this is achieved by a combination of induction hypothesis and a primary decomposition and intermediate regularity bound for the special fiber due to the first two authors \cite{HongHuang2026}. Finally, results in \cite{ConcaTsakiris2026} enable us to reduce the proof (\S \ref{subsection:Reduction}) to the case where the number $k$ of subspaces is the binomial number ${j +c-1 \choose c}$, thus greatly facilitating induction. 

We are grateful to Aldo Conca for his comments on this work and for many other inspiring discussions. 

\section{Preliminaries} \label{section:Preliminaries}

For ease of reference, we concisely organize in this section notation and existing results that we will need for the proof of Theorem \ref{thm:main} in the next section (\S \ref{section:Proof-Main}).

\subsection{Basic notation}

With $\KK$ an infinite field, $S = \KK[x_0,...,x_n]$ will be the polynomial ring of dimension $n+1$ equipped with the standard grading. We denote by $\mathfrak{m}$ the maximal homogeneous ideal of $S$. If $M$ is a graded $S$-module and $d$ is a positive integer, $[M]_d$ will denote the $\KK$-vector space of degree $d$ homogeneous elements of $M$; in particular $[S]_1$ is the $(n+1)$-dimensional vector space of linear forms of $S$. When $\ell$ is a positive integer, $[\ell]$ indicates the set $\{1,\dots,\ell\}$. 

\subsection{Castelnuovo-Mumford Regularity}

The \emph{Castelnuovo-Mumford regularity} $\reg(M)$ of a finitely generated graded $S$-module $M$ is defined as the largest integer $q+d$ such that the degree $d$ component of the local cohomology module $H_{\mf}^q(M)$ is non-zero. 

The following is a classical theorem of Derksen \& Sidman (Theorem 2.1 in \cite{derksen2002sharp}). Prior to the theorem of Conca \& Tsakiris \cite{ConcaTsakiris2026} mentioned in \S \ref{section:Introduction}, it provided the sole bound for $\reg(I_X)$, beyond arrangements of (general) points, lines and hyperplanes.

\begin{proposition}[\cite{derksen2002sharp}] \label{prp:Derksen-Sidman}
Let $P_1,\dots,P_k$ be ideals of $S$ generated by linear forms. Then 
$$\reg \left(\cap_{i \in [k]} P_i \right) \le k.$$
\end{proposition}

Next, we will need to be able to compare the regularity of $I_X$ after deleting or adding a general subspace. The required device for this is \cite[Proposition 22]{ConcaTsakiris2026}. To state it, with $c \in [n+1]$ we let $L_c$ be the ideal of $S$ generated by $c$ general linear forms.  

\begin{proposition}[\cite{ConcaTsakiris2026}]  \label{prp:Lc vs L(c+1)}
Let $J$ be a non-zero saturated homogeneous ideal $J$ and let $c \in [n]$. Then $$ \reg(J \cap L_c) \ge \reg(J \cap L_{c+1}) \ge \reg(J).$$
\end{proposition}

\subsection{Rank functions and polymatroids associated to subspace arrangements} \label{subsection:rank functions}

A collection $\V = \{V_i : \, i \in [k]\}$ of linear subspaces of $[S]_1$, where $k$ is a positive integer, gives rise to a \emph{rank function} ${\rk}_{\V}: 2^{k} \rightarrow \NN$ that takes any subset $A \subseteq [k]$ to 
$$ {{\rk}_\V}(A) := \dim_{\KK} \sum_{i \in A} V_i.$$ 

Taking the \emph{Dilworth truncation} \cite{Fujishige} of ${\rk}_\V$ gives another rank function $\rk^*_{\V}: 2^{k} \rightarrow \NN$ that takes the empty set to zero and any non-empty $A \subseteq [k]$ to
$$ {\rk}_{\V}^*(A) := \min_{A = \bigsqcup_{i \in [p]} A_i} \left[ \sum_{i \in [p]} {\rk}_{\V}(A_i) - p \right],$$ 

\noindent where the minimum ranges over all possible partitions of $A$. The rank function ${\rk}^*_{\V}$ induces a discrete polymatroid $P(V)^* \subseteq \NN^k$, which is the set 
$$ P(V)^* = \left\{x \in \NN^k: \, \sum_{i \in A} x_i \le {\rk}_\V^*(A), \, \, \, \text{for every non-empty} \, \, \, A \subseteq [k] \right\}.$$ 

\noindent Conca \& Tsakiris \cite{ConcaTsakiris2022} showed that $P(V)^*$ plays an intrinsic role in describing invariants of the \emph{product ideal} associated to $\V$; we review this next, as needed.

\subsection{Betti numbers of $J$}

For every $i \in [k]$ let $P_i$ be the ideal of $S$ generated by the elements in $V_i \subseteq [S]_1$. Set $J = \prod_{i \in [k]} P_i$, which we refer to as the product ideal associated to the subspace arrangement $\V$. The Betti numbers of $J$ can be read off from the polymatroid $P(\V)^*$:

\begin{proposition}[Corollary 2.4(iii) in \cite{ConcaTsakiris2022}] \label{prp:Betti}
The $i$-th Betti number of $J$ is given by 
$$\beta_i(J) = \sum_{x \in P(\V)^*} \binom{|x|}{i},$$ where 
$|x| = \sum_{i \in [k]} x_i$ for $x \in \NN^k$.
\end{proposition}

\subsection{Primary decomposition and associated primes of $J$} \label{subsection:PrimaryDecomposition}

A primary decomposition of $J$ has been known due to Conca \& Herzog:

\begin{proposition}[Lemma 3.2 in \cite{ConcaHerzog2003}] \label{prp:primary decomposition}
A possibly redundant primary decomposition of the product ideal $J = \prod_{i \in [k]} P_i$ is given by 
$$J = \bigcap_{\emptyset \neq A \subseteq [k]} \left(\sum_{i \in A} P_i \right)^{|A|}.$$
\end{proposition}

As Conca \& Tsakiris showed, $P(\V)^*$ also governs the associated primes of $J$:

\begin{proposition}[Proposition 3.1 in \cite{ConcaTsakiris2022}] \label{prp:associated primes}
For $A \subseteq [k]$, $\sum_{i \in A} P_i \in \Ass(S/J)$ if and only if 
\begin{enumerate}[label=(\roman*)]
\item ${\rk}_{\V}(A) < {\rk}_{\V}(B)$ for any $B \supsetneq A$, and
\item ${\rk}_{\V}^*(A) = {\rk}_{\V}(A)-1$.
\end{enumerate}
\end{proposition}

\begin{remark} \label{rem:irredundant-primary-decomposition}
A combination of Propositions \ref{prp:primary decomposition} and \ref{prp:associated primes} provides an irredundant primary decomposition for the product ideal $J$.
\end{remark}

When the subspace arrangement $\V$ is \emph{linearly general}, i.e. for every $A \subseteq [k]$ we have 
\begin{align*}
\dim_{\KK} \sum_{i \in A} V_i = \min\left\{n+1, \sum_{i \in A} \dim_{\KK} V_i \right\},
\end{align*} the primary decomposition of the product ideal $J$ becomes particularly simple:

\begin{proposition}[Proposition 3.4 in \cite{ConcaHerzog2003}] \label{prp:primary-decomposition-linearly-general}
If $\V$ is a linearly general subspace arrangement, then a primary decomposition of $J$ is given by the following formula:
\begin{align*}
J = P_1\cdots P_k = P_1 \cap \cdots \cap P_k \cap \mathfrak{m}^k.
\end{align*}
\end{proposition}
Recall that the saturation of a homogeneous ideal $I$ is defined as $I^{\sat}:=I:\mf^{\infty}$; while its saturation index $\sat(I)$ is defined as the smallest integer $d$ such that $[I]_{d'} = [I^{\sat}]_{d'}$ for any $d'\ge d$. Thus Proposition \ref{prp:primary-decomposition-linearly-general} of Conca \& Herzog says that, when $\V$ is linearly general, the \emph{intersection ideal} $P_1 \cap \cdots \cap P_k$ is the saturation of the product ideal $J$, and the saturation index of $J$ does not exceed $k$. More recently, Conca \& Tsakiris characterised when $J$ is saturated: 

\begin{proposition}[Corollary 3.3 in \cite{ConcaTsakiris2022}]\label{prp:J-saturated}
If $\V$ is a linearly general subspace arrangement, then 
\[
J=P_1\cap\cdots\cap P_k
\quad\Longleftrightarrow\quad
\sum_{i=1}^k\dim_{\KK}V_i\le k+n-1.
\]
\end{proposition}

\subsection{Generalized star configurations} \label{subsection:generalized-star-configurations}

An arrangement of $k$ hyperplanes in projective space and an integer $1 \le c \le k$ give rise to a subspace arrangement by considering all $c$-fold intersections among the $k$ hyperplanes. Such a projective scheme is known as a \emph{star configuration} and its properties have been studied by Geramita, Harbourne \& Migliore in \cite{StarConfigurations}; in particular its vanishing ideal is known to have a linear resolution. One of the ingredients of the proof of our Theorem \ref{thm:main} is a regularity bound for the vanishing ideal of a certain type of subspace arrangements introduced in a more general context by the first two authors of the present manuscript in \cite{HongHuang2026}, termed \emph{generalized star configurations}.

With $P_1,\ldots,P_k$ ideals of $S$ generated by linear forms as above (that is, with $P_i$ generated by the linear forms $V_i \subseteq [S]_1$), and $1\le c\le k$, the $c$th generalized star configuration of the $P_i$'s is defined by the family of ideals of the form $\sum_{i\in T} P_i$, where $T$ ranges across all subsets of $[k]$ with $|T| = c$. The ideal 
\[
I_{c,k}:=\bigcap_{\substack{T\subseteq[k]\\|T|=c}}\left(\sum_{i\in T}P_i\right),
\] obtained by intersecting all the ideals in this family, is the vanishing ideal of the union of all $c$-fold intersections of the linear spaces defined by the $P_i$'s. Further set
\[
J_{c,k}:=\sum_{\substack{T\subseteq[k]\\|T|=k-c+1}}\prod_{i\in T}P_i,
\] and note that for $c=1$, we have $I_{k,1}=P_1\cap \cdots \cap P_k$ and  
$J_{k,1}=P_1\cdots P_k$. 

The next two propositions generalize Propositions \ref{prp:primary decomposition} and \ref{prp:primary-decomposition-linearly-general} respectively.

\begin{proposition}[Proposition~5.4 in \cite{HongHuang2026}]\label{prp:generalized-star-primary-decomposition}
A possibly redundant primary decomposition of $J_{c,k}$ is given by 
\[
J_{c,k}=
\bigcap_{c\le q\le k}I_{q,k}^{(q-c+1)}=
\bigcap_{\substack{T\subseteq[k]\\|T|\ge c}}
\left(\sum_{i\in T}P_i\right)^{|T|-c+1}.
\]
\end{proposition}

\begin{proposition}[Corollary~5.5 in \cite{HongHuang2026}]\label{cor:linearly-general-star-saturation}
If $\V$ is linearly general, then $J_{c,k}=I_{c,k}\cap\mf^{k-c+1}$.
\end{proposition}

Finally, when the ground subspace arrangement $\V$ consists of general linear spaces, the regularity of the ideal of a generalized star configuration can be neatly bounded:

\begin{proposition}[follows from Theorem~1.1 in \cite{HongHuang2026}]\label{prp:generalized-star-regularity}
If the $V_i$'s are general, then 
\[
\reg(I_{c,k})\le\reg(I_{1,k})=\reg(P_1\cap\cdots\cap P_k).
\]
\end{proposition}

\section{Proof of Theorem \ref{thm:main}} \label{section:Proof-Main}

\subsection{The lower bound}

We first establish the lower bound statement of Theorem \ref{thm:main}. This is a simple deduction, following from the known Hilbert function of general points and the relationship between the initial degree of the vanishing ideal of a closed subscheme in $\mathbb{P}^n$ and that of its general hyperplane section. Precisely, we need the following two lemmas. 

\begin{lemma} \label{lem:regularity of k points}
With $j$ a positive integer, the ideal of ${j+n-1 \choose n}$ general points in $\PP_{\KK}^n$ has regularity $j$ and a linear resolution.
\end{lemma}
\begin{proof}
The Hilbert function of the ideal $I$ of ${j+n-1 \choose n}$ general points in $\PP_{\KK}^n$ is known \cite{geramita1983hilbert} to be 
\begin{align*}
\HF(I,d) = \max \left\{0, {d + n \choose n} - {j+n-1 \choose n} \right\}.
\end{align*} From this formula we read that $I$ vanishes at degrees $\le j-1$, and that the regularity of the Hilbert function of $I$ (that is, the smallest degree from which the Hilbert function agrees with the Hilbert polynomial thereafter) is
\begin{align*}
{\reg}_{\text{HF}} (I) = j-1.
\end{align*} As $I$ is saturated and $S/I$ has Krull dimension $1$, the only potentially non-zero local cohomology module of $S/I$ supported at $\mathfrak{m}$ is $H_{\mathfrak{m}}^1(S/I)$. Hence, Serre's formula reads
\begin{align*}
\HF(S/I,d) - P_{S/I}(d) = - \dim_{\KK} \left[H_\mathfrak{m}^1(S/I) \right]_d,
\end{align*} where $P_{S/I_X}$ is the Hilbert polynomial of $S/I$. We infer that 
\begin{align*}
{\reg}_{\text{HF}} (S/I) = \reg(S/I).
\end{align*} As the regularity of the Hilbert function of $S/I$ agrees with that of $I$, we conclude that 
\begin{align*}
\reg(I) = {\reg}_{\text{HF}} (I)+1 = j.
\end{align*} As $I$ has regularity $j$ and vanishes at degrees less than $j$, it must have a linear resolution.
\end{proof}

For a homogeneous ideal $I$, $\indeg(I)$ stands for the \emph{initial degree} of $I$, which is the smallest degree from which $I$ becomes non-zero thereafter.

\begin{lemma} \label{lem:ascencion of vanishing degree}
Let $Y$ be a closed subscheme of $\PP^n$ and let $H$ be a general hyperplane. Denote by $\overline{Y}\hookrightarrow H\cong \PP^{n-1}$ the hyperplane section of $Y$ by $H$. Then 
\[
\indeg(I_Y)\ge \indeg(I_{\overline{Y}}).
\]
\end{lemma}
\begin{proof}
Let $\ell$ be a linear form defining $H$. Since $H$ is general and $I_Y$ is saturated, $\ell$ is $S/I_Y$-regular. Hence $I_Y:\ell=I_Y$, and we have a short exact sequence of graded $S$-modules
\[
0\longrightarrow I_Y(-1)\stackrel{\ell}{\longrightarrow}I_Y
\longrightarrow\frac{I_Y+(\ell)}{(\ell)}\longrightarrow0.
\]
By definition $I_{\overline{Y}} = \Big(\frac{I_Y+(\ell)}{(\ell)}\Big)^{\sat}$. With $d=\indeg(I_Y)$, since $[I_Y]_{d-1}=0$ and $[I_Y]_d\neq0$, the short exact sequence gives
\[
0\neq[I_Y]_d\cong\left[\frac{I_Y+(\ell)}{(\ell)}\right]_d
\subseteq \Big[I_{\overline{Y}}\Big]_d,
\]
and so indeed $\indeg(I_{\overline{Y}})\le d=\indeg(I_Y)$.
\end{proof}

Since $X$ is the union of $k$ codimension-$c$ general linear spaces, intersecting it with a general linear space of dimension $c$ yields $k$ general points in $\mathbb{P}^{c}$; call this scheme $Z \subset \PP_\KK^c$. As $Z$ can also be obtained by intersecting $X$ successively with $n-c$ general hyperplanes, we may apply Lemma \ref{lem:ascencion of vanishing degree} successively $n-c$ times to obtain $\indeg(I_X) \ge \indeg(Z)$. By definition of $j_1$, $Z$ contains at least ${j_1 + c-1 \choose c}$ general points; call this scheme $Z' \subset \mathbb{P}^c$. Then 
$$j_1 = \indeg(Z') \le \indeg(Z) \le \indeg(I_X),$$

\noindent where the first equality is by Lemma \ref{lem:regularity of k points}, and the second one is a fortiori because $Z' \subseteq Z$. But now we are done, because the initial degree of a homogenous ideal always bounds from below its Castelnuovo-Mumford regularity. The remaining of the manuscript is thus devoted to proving the upper bound statement of Theorem \ref{thm:main}.

\subsection{Reduction to $k=\binom{j+c-1}{c}$} \label{subsection:Reduction}
Recall that $j_2$ is the minimum integer such that $k \le {j_2+c-1 \choose c}$.
Inductive application of Proposition \ref{prp:Lc vs L(c+1)} furnishes 
\[ 
    \reg(I_X) \le  \reg(I_{X_1}),
\]
where $X_1$ is the union of $\binom{j_2+c-1}{c}$ codimension-$c$ general linear spaces in $\PP^n$. 
Thus it suffices to prove the theorem for $X_1$, and the rest of the proof is devoted to proving:

\begin{theorem} \label{thm:main_k'}
Let $X$ be the reduced union of ${j+c-1 \choose c}$ general linear spaces of codimension $c$ in $\PP^n$, where $j\ge 1$, $n\ge 2$ and $1\le c \le n$. Then $\reg(I_X) \le {n+c-3 \choose c-1} \, j $.
\end{theorem}

\subsection{Induction hypothesis} \label{subsection:induction-hypothesis}

Denote by $\mathcal{R}_{j,c,n}$ the assertion of Theorem~\ref{thm:main_k'}, with $j \ge 1$, $n\ge2$ and $1\le c\le n$. We apply induction on $j, c$ and $n$, with the bases for the induction dealt as follows. When $j=1$, $X$ consists of a single subspace; therefore $\reg(I_X) = 1$ and the statement is trivially true; so we may assume $j>1$. When $c=1$, $X$ consists of the reduced union of distinct hyperplanes; this forces $I_X$ to be principal of regularity equal to the number of hyperplanes, again rendering the statement trivial. Finally, when $n = c$, $X$ consists of a union of ${j+c-1 \choose c}$ general points; then the statement follows from Lemma \ref{lem:regularity of k points}, which asserts that $\reg(I_X) = j$. In what follows, we will be assuming that $\mathcal{R}_{j,c-1,n-1}, \, \mathcal{R}_{j-1,c,n-1}$ and $\mathcal{R}_{j-1,c,n}$ are true and set to prove that $\mathcal{R}_{j,c,n}$ is true, with $n>c\ge2$ and $j>1$.

\subsection{The parametric ideals $I_{\xi,t}$ and $J_{\xi,t}$}\label{subsection:parametric-ideals}

Recall $S=\KK[x_0,\ldots,x_n]$. With $j\ge1$, fix $k={j+c-1\choose c}$ and $k'={j+c-2\choose c-1}$. For $1\le i\le k$, $0\le p\le n$, $1\le q\le c$, let $\xi_{i,p,q}$ be indeterminates over $\KK$ and let $\EE$ be the algebraic closure of the field of rational functions in the $\xi_{i,p,q}$'s over $\KK$. Consider the extended graded polynomial ring
\[R=S\otimes_{\KK}\EE=\EE[x_0,\ldots,x_n],\] 
where $\deg(x_i)=1$ for every $i$ and $\deg(e)=0$ for every $e \in \EE$. Define linear forms in $R$ as
\[\ell_{i,q}=\sum_{p=0}^{n}\xi_{i,p,q}x_p
\quad(1\le i\le k,\ 1\le q\le c).\]

\noindent With $t$ a new indeterminate, we extend the grading of $R$ to the polynomial ring $R[t]$ by setting $\deg(t)=0$. With $\ell_{i,q}$ for $1 \le q \le c$ general linear forms of $S$ generating the vanishing ideal of the $i$th linear space $X_i \subset X$, we define ideals in $R[t]$ as
\[
L_{\xi,t,i}:=
\begin{cases}
(\ell_{i,1},\ldots,\ell_{i,c-1},x_0+t\ell_{i,c}),& \text{if \, }1\le i\le k',\\
(\ell_{i,1},\ldots,\ell_{i,c}),& \text{if \, } k'<i\le k.
\end{cases}
\] Note that each $L_{\xi,t,i}$ is still generated by $c$ linear forms (though not general), with the $q$-th generator of $L_{\xi,t,i}$ being $\ell_{i,q}$ except the last generator of the first $k'$ $L_{\xi,t,i}$'s. Set
\[
I_{\xi,t}:=\bigcap_{i=1}^{k}L_{\xi,t,i},
\qquad
J_{\xi,t}:=\prod_{i=1}^{k}L_{\xi,t,i}.
\]

\subsection{The generic fiber ideals $I_{\xi,\eta}$ and $J_{\xi,\eta}$}\label{subsection:generic-fiber-ideals}

With $\EE(t)$ the field of rational functions in $t$ over $\EE$, set
\[
R(t)=R[t]\otimes_{\EE[t]}\EE(t)=\EE(t)[x_0,\ldots,x_n].
\]
For $1 \le i \le k$ we set $L_{\xi,\eta,i} = L_{\xi,t,i}R(t)$ to be the extension of the ideal $L_{\xi,t,i}$ in $R(t)$. Inside $[R(t)]_1$, we consider the subspace arrangement
\[
\V_{\xi,\eta}=\big([L_{\xi,\eta,i}]_1:1\le i\le k\big).
\]

\noindent Recalling terminology from \S \ref{subsection:rank functions} and \S\ref{subsection:PrimaryDecomposition}, we have:

\begin{lemma}\label{lem:rank*-Vt}
The subspace arrangement $\V_{\xi,\eta}$ is linearly general,
and for every $A\subseteq[k]$,
\[
{\rk}_{\V_{\xi,\eta}}^*(A)=\min\{(c-1)|A|,n\}.
\]
\end{lemma}

\begin{proof}
Fix a nonempty $A\subseteq[k]$. Write $A_{\le k'}:=A\cap[k']$ and $A_{>k'}:=A\setminus[k']$. We construct an $(n+1)\times(c|A|)$ matrix $M_A$ over $\EE(t)$ whose columns are the coefficient vectors of the generators of $L_{\xi,\eta,i}$ for $i\in A$. Up to reordering, its entries are
\begin{align*}
1+t\xi_{i,0,c}&:i\in A_{\le k'},\\
t\xi_{i,p,c}&:i\in A_{\le k'},\quad (1\le p\le n)\\
\xi_{i,p,q}&:i\in A,\quad (0\le p\le n, \, 1\le q<c)\\
\xi_{i,p,c}&:i\in A_{>k'},\quad (0\le p\le n).
\end{align*}

Since the $\xi_{i,p,q}$'s and $t$ are jointly algebraically independent over $\KK$, the entries of $M_A$ are algebraically independent over $\KK(t)$. Hence every maximal minor of $M_A$ is nonzero in $\EE(t)$. In particular, the rank of $M_A$ over $\EE(t)$ is $\min\{c|A|,n+1\}$. In other words,
\[
{\rk}_{\V_{\xi,\eta}}(A)=\min\{c|A|,n+1\}, \tag{$\dagger$}
\]
and $\V_{\xi,\eta}$ is indeed linearly general.

The second assertion of the lemma is true when $A=\varnothing$, since by definition ${\rk}_{\V_{\xi,\eta}}^*(\varnothing)=0$. When $A \neq \varnothing$, partitioning $A$ with one cell and $|A|$ singleton cells, gives
\[
{\rk}_{\V_{\xi,\eta}}^*(A)\le
\min\left\{{\rk}_{\V_{\xi,\eta}}(A)-1,\sum_{i\in A}\big({\rk}_{\V_{\xi,\eta}}(\{i\})-1\big)\right\}
\le\min\{(c-1)|A|,n\}, \tag{$\dagger \dagger$}
\] where we have used ($\dagger$) for the last inequality. When ${\rk}_{\V_{\xi,\eta}}^*(A)\ge n$, one sees from ($\dagger \dagger$) that equality already holds throughout. Hence, we may assume ${\rk}_{\V_{\xi,\eta}}^*(A)<n$. Let $A=\bigsqcup_{\alpha\in[s]}A_\alpha$ be a partition computing ${\rk}_{\V_{\xi,\eta}}^*(A)$. Then ${\rk}_{\V_{\xi,\eta}}(A_\alpha)\le n$ for every $\alpha$, so necessarily ${\rk}_{\V_{\xi,\eta}}(A_\alpha)  = c |A_\alpha|$ from ($\dagger$). Hence, 
\[
{\rk}_{\V_{\xi,\eta}}^*(A)
=\sum_{\alpha\in[s]}\big({\rk}_{\V_{\xi,\eta}}(A_\alpha)-1\big)
=\sum_{\alpha\in[s]}\big(c|A_\alpha|-1\big)
=c|A|-s\ge(c-1)|A|.
\]
Combining this with ($\dagger \dagger$) completes the proof.
\end{proof}

Define ideals of $R(t)$ as $I_{\xi,\eta}:=\bigcap_{i=1}^k L_{\xi,\eta,i}$ and $J_{\xi,\eta}:=\prod_{i=1}^k L_{\xi,\eta,i}$. 

\begin{lemma} \label{lem:Jc-primary-decomposition}
With $\mf_{R(t)}$ the maximal homogeneous ideal of $R(t)$, we have
\begin{align*}
J_{\xi,\eta}=I_{\xi,\eta}\cap\mf_{R(t)}^k,
\qquad
\big(J_{\xi,\eta}\big)^{\sat}=I_{\xi,\eta}.
\end{align*}
\end{lemma}
\begin{proof}
This follows from Lemma~\ref{lem:rank*-Vt} and Proposition~\ref{prp:primary-decomposition-linearly-general}.
\end{proof}

\subsection{The special fiber ideals $I_{\xi,0}$ and $J_{\xi,0}$}
\label{subsection:special-fiber-ideals}

For each $1\le i\le k$, define ideals $L_{\xi,0,i}$ of $R$ by
\[
L_{\xi,0,i}:=
\begin{cases}
(x_0,\ell_{i,1},\ldots,\ell_{i,c-1}),&1\le i\le k',\\
(\ell_{i,1},\ldots,\ell_{i,c}),&k'<i\le k.
\end{cases}
\]
Inside $[R]_1$, define the subspace arrangement
\[
\V_{\xi,0}=\big([L_{\xi,0,i}]_1:1\le i\le k\big).
\]
As $\V_{\xi,0}$ need not be linearly general, it is surprising that its rank function ${\rk}_{\V_{\xi,0}}^*$ coincides with the rank function ${\rk}_{\V_{\xi,\eta}}^*$ of the linearly general subspace arrangement $\V_{\xi,\eta}$. This is a crucial ingredient in the proof of Theorem~\ref{thm:main}.

\begin{lemma} \label{lem:rank*-V0}
For any $A\subseteq[k]$ we have that $${\rk}_{\V_{\xi,0}}^*(A)=\min\{(c-1)|A|,n\}.$$
\end{lemma}

\begin{proof}
The case $A=\varnothing$ follows from ${\rk}_{\V_{\xi,0}}^*(\varnothing)=0$. By a similar consideration as in the proof of Lemma~\ref{lem:rank*-Vt}, one observes that, for nonempty $A\subseteq[k]$,
\[
{\rk}_{\V_{\xi,0}}(A)=
\begin{cases}
\min\{c|A_{>k'}|,n+1\},&A_{\le k'}=\varnothing,\\
\min\{1+(c-1)|A_{\le k'}|+c|A_{>k'}|,n+1\},&A_{\le k'}\ne\varnothing.
\end{cases}
\]

The rest of the proof proceeds as in the proof of Lemma~\ref{lem:rank*-Vt}. Selecting the two extremal partitions with one cell and $|A|$ cells gives
\[
{\rk}_{\V_{\xi,0}}^*(A)\le\min\{(c-1)|A|,n\}.
\]
To prove that in fact we have equality, let $A=\bigsqcup_{\alpha\in[s]}A_\alpha$ be a partition that computes ${\rk}_{\V_{\xi,0}}^*(A)$. We may assume ${\rk}_{\V_{\xi,0}}^*(A)<n$, so that ${\rk}_{\V_{\xi,0}}(A_\alpha)\le n$ for every $\alpha\in[s]$. The rank formula above then gives
\[
{\rk}_{\V_{\xi,0}}(A_\alpha)-1\ge(c-1)|A_\alpha|.
\]
Consequently,
\[
{\rk}_{\V_{\xi,0}}^*(A)=\sum_{\alpha\in[s]}\big({\rk}_{\V_{\xi,0}}(A_\alpha)-1\big)
\ge(c-1)|A|,
\]
and the proof of the lemma is concluded.
\end{proof}

We define the ideal $J_{\xi,0}$ of $R$ as 
\[
J_{\xi,0}:=\prod_{i=1}^{k}L_{\xi,0,i}
=\bigg(\prod_{i=1}^{k'}(x_0,\ell_{i,1},\ldots,\ell_{i,c-1})\bigg)
\bigg(\prod_{i=k'+1}^{k}(\ell_{i,1},\ldots,\ell_{i,c})\bigg)
\] and define $I_{\xi,0}:=(J_{\xi,0})^{\sat}$ to be its saturation. By $\mf_R$ we indicate the maximal homogeneous ideal of $R$.

\begin{lemma}\label{lem:J0-primary-decomposition}
Let $\mathcal{T}$ be the set of all subsets $A\subseteq[k']$ with $(c-1)|A|<n$.
Then a primary decomposition for $J_{\xi,0}$ and $I_{\xi,0}$ can be read from the formulas $J_{\xi,0}=I_{\xi,0}\cap\mf_R^k$ and 
\[
I_{\xi,0}=
\Bigg(\bigcap_{A \in \mathcal{T}}
\left(x_0,\ell_{i,q}:i\in A,\ 1\le q\le c-1\right)^{|A|}\Bigg)
\cap\left(\bigcap_{k'<i\le k}(\ell_{i,1},\ldots,\ell_{i,c})\right).
\] 
\end{lemma}

\begin{proof}
We apply Remark~\ref{rem:irredundant-primary-decomposition} to the product ideal $J_{\xi,0}$. First, by condition (i) of Proposition~\ref{prp:associated primes}, we need to identify those nonempty $A$'s for which ${\rk}_{\V_{\xi,0}}(A)<{\rk}_{\V_{\xi,0}}(B)$ whenever $B\supsetneq A$. The entire ground set $A=[k]$ trivially satisfies this condition, so suppose $\varnothing\ne A\subsetneq[k]$. If ${\rk}_{\V_{\xi,0}}(A)$ attains the maximal possible value $n+1$, then the required condition is clearly violated because ${\rk}_{\V_{\xi,0}}(A)={\rk}_{\V_{\xi,0}}([k])$.
If on the other hand ${\rk}_{\V_{\xi,0}}(A)<n+1$, then a similar consideration as in the proof of Lemma~\ref{lem:rank*-Vt} shows that for any $i\in[k]\setminus A$,
\[
{\rk}_{\V_{\xi,0}}(A\cup\{i\})\ge {\rk}_{\V_{\xi,0}}(A)+1.
\]
In summary, condition (i) of Proposition~\ref{prp:associated primes} is satisfied precisely by $A=[k]$ and any nonempty $A\subsetneq[k]$ with ${\rk}_{\V_{\xi,0}}(A)\le n$; call $\mathscr A$ this set of $A$'s.

Now, among the $A\in\mathscr A$ we need to identify the ones that satisfy condition (ii) of Proposition~\ref{prp:associated primes}, that is
\[
{\rk}_{\V_{\xi,0}}^*(A)={\rk}_{\V_{\xi,0}}(A)-1.
\]
By Lemma~\ref{lem:rank*-V0}, this equality becomes
\[
\min\{(c-1)|A|,n\}={\rk}_{\V_{\xi,0}}(A)-1.
\]
Let $A\in\mathscr A$ with ${\rk}_{\V_{\xi,0}}(A)\le n$. Let us use the description of ${\rk}_{\V_{\xi,0}}(A)$ given in the beginning of the proof of Lemma~\ref{lem:rank*-V0}. If $A_{\le k'}=\varnothing$, the formula gives
\[
{\rk}_{\V_{\xi,0}}(A)=\min\{c|A|,n+1\},
\]
and coupled with the assumption ${\rk}_{\V_{\xi,0}}(A)\le n$, implies that
\[
{\rk}_{\V_{\xi,0}}(A)=c|A|\le n,
\]
so that in particular $(c-1)|A|<n$. These render the above equality
\[
(c-1)|A|=c|A|-1,
\]
that is $|A|=1$. Hence, the only associated primes of $R/J_{\xi,0}$ corresponding to an $A\in\mathscr A$ with $A_{\le k'}=\varnothing$ are the $(\ell_{i,1},\ldots,\ell_{i,c})$'s for every $i>k'$.

If on the other hand $A_{\le k'}\ne\varnothing$, the condition becomes
\begin{align*}
\min\{(c-1)|A|,n\}
&={\rk}_{\V_{\xi,0}}(A)-1\\
&=\min\{1+(c-1)|A_{\le k'}|+c|A_{>k'}|,n+1\}-1\\
&=(c-1)|A|+|A_{>k'}|,
\end{align*}
where for the third equality we have used that ${\rk}_{\V_{\xi,0}}(A)\le n$. For the same reason, the right-hand side is at most $n-1$, forcing $(c-1)|A|<n$. Hence
\[
(c-1)|A|=(c-1)|A|+|A_{>k'}|,
\]
that is $A_{>k'}=\varnothing$. Note also ${\rk}_{\V_{\xi,0}}(A) = (c-1)|A|+1$. We conclude that a prime ideal 
\[
\left(x_0,\ell_{i,q}:i\in A,\ 1\le q\le c-1\right)
\] with $A_{\le k'}\ne\varnothing$ is an associated prime of $R/J_{\xi,0}$ if and only if $A \subseteq [k']$ and $(c-1)|A| < n$.
\end{proof}

\subsection{A flat family induced by \texorpdfstring{$J_{\xi,t}$}{J} } \label{subsection:flat-family}

The $\EE$-algebra homomorphism $\Phi_{\xi,t}:\EE[t] \rightarrow R[t] / J_{\xi,t}$ induces a projective morphism 
\begin{align*}
\Psi_{\xi,t}:
\Proj \left(R[t]/J_{\xi,t}\right) \rightarrow \Spec \left(\EE[t]\right).
\end{align*}

The following is a key lemma in the proof of Theorem \ref{thm:main}.

\begin{lemma} \label{lem:flat-family}
The morphism $\Psi_{\xi,t}$ is flat.
\end{lemma}

We will give two different proofs of Lemma \ref{lem:flat-family} in \S \ref{subsubsection:flat-family-first-proof}
and \S \ref{subsubsection:flat-family-second-proof}. The first proof relies on combinatorial arguments for subspace arrangements and it will reveal that substituting different values $e\in\EE$ for $t$ in $J_{\xi,t}$ gives ideals that have the same graded Betti numbers (which is stronger than saying that the ideals have the same Hilbert polynomial). The second proof relies on establishing a primary decomposition of $J_{\xi,t}$, and it will reveal that the ring homomorphism $\EE[t] \rightarrow R[t] / J_{\xi,t}$ is itself flat (which is a stronger statement than merely $\Psi_{\xi,t}$ being flat). 

With Lemma~\ref{lem:flat-family} at hand, we can now establish a comparison that allows us to study the original subspace arrangement through the special fiber.

\begin{lemma} \label{lem:reg-c<=reg-0}
We have that \(
\reg\big(I_{\xi,\eta}\big)\le\reg(I_{\xi,0}).
\)

\end{lemma}
\begin{proof}
With $\AA=\Spec(\EE[t])$, let $\mathcal X=\Proj(R[t]/J_{\xi,t})$ and $\J$ be the ideal sheaf on $\PP_\AA^n$ induced by the homogeneous ideal $J_{\xi,t}$ of $R[t]$. We have a short exact sequence of sheaves on $\PP_\AA^n$
\[
0\rightarrow \J \rightarrow\O_{\PP_\AA^n}
\rightarrow\O_{\mathcal X}\rightarrow0.
\]
By Lemma~\ref{lem:flat-family}, the $\O_{\PP_\AA^n}$-module $\O_{\mathcal X}$ is flat over $\AA$. Since both $\O_{\PP_\AA^n}$-modules $\O_{\mathcal X}$ and $\O_{\PP_\AA^n}$ are flat over $\AA$, so is $\J$ by the behavior of flatness on exact sequences, and hence so is $\J(d)$ for any integer $d$, because the twisting functor is exact.

Theorem III.12.8 in \cite{hartshorneAG}, applied to the projective morphism $\PP_\AA^n\rightarrow\AA$ and to the flat over $\AA$ $\O_{\PP_\AA^n}$-module $\J(d)$, gives that for each $i\ge0$ the function
\[
u\in\AA\longmapsto\dim_{\kappa(u)}H^i\big(\PP_{\kappa(u)}^n,\J_{u}(d)\big)
\]
is upper-semicontinuous, where $\kappa(u)$ is the residue class field of $u$ and $\J_{u}(d)$ is the fiber sheaf $\big(J_{\xi,t}\otimes_{\EE[t]} \kappa(u)\big)^\sim(d)$. So there is a dense open set $\sU_{i,d}\subseteq\AA$ where the function attains its minimal value. In particular, $\eta\in\sU_{i,d}$, where $\eta$ is the generic point of $\AA$. Denoting by $0\in\AA$ the origin, we have for any $i$ and $d$ that
\[  
\dim_{\EE(t)}H^i\big(\PP_{\EE(t)}^n,\J_{\eta}(d)\big)
\le\dim_{\EE}H^i\big(\PP_\EE^n,\J_{0}(d)\big).
\]

Now, by the flatness of localization, $\J_\eta = \big(J_{\xi,\eta} R(t)\big)^{\sim}$. As the saturation of $J_{\xi,\eta} R(t)$ defines the same ideal sheaf, Lemma \ref{lem:Jc-primary-decomposition} gives that $\J_\eta$ is the ideal sheaf on $\PP_{\EE(t)}^n$ defined by $I_{\xi,\eta} R(t)$. Next, by the flatness of $\O_{\mathcal X}$, $\J_0$ is the ideal sheaf on $\PP_\EE^n$ defined by the homogeneous ideal $I_{\xi,0} = (J_{\xi,0})^{\sat}$ of $R$ (\S \ref{subsection:special-fiber-ideals}).

For every $i\ge1$ we have a well-known isomorphism of $\EE(t)$-vector spaces
\[
H^i\big(\PP_{\EE(t)}^n,\J_{\eta}(d)\big)
\cong
\left[H_{\mf_{R(t)}}^{i+1}(I_{\xi,\eta})\right]_d,
\]
and similarly an isomorphism of $\EE$-vector spaces
\[
H^i\big(\PP_\EE^n,\J_{0}(d)\big)
\cong
\left[H_{\mf_R}^{i+1}(I_{\xi,0})\right]_d.
\]
It follows that for every $d$ and $i\ge2$
\[
\dim_{\EE(t)}\left[H_{\mf_{R(t)}}^i(I_{\xi,\eta})\right]_d
\le\dim_\EE\left[H_{\mf_R}^i(I_{\xi,0})\right]_d.
\]
The same inequality holds for $i=0,1$, because the $0$th and $1$st local cohomology modules of the saturated ideals $I_{\xi,\eta}$ and $I_{\xi,0}$ are zero. Hence ${\reg}_{R(t)}(I_{\xi,\eta})\le{\reg}_R(I_{\xi,0})$ as claimed.
\end{proof}

\subsubsection{First proof of flatness via rank functions of $\mathcal{V}_{\xi,\eta}$, $\mathcal{V}_{\xi,0}$ and $\mathcal{V}_{\xi,e}$}  \label{subsubsection:flat-family-first-proof}
\emph{\underline{1st Proof of Lemma \ref{lem:flat-family}.}} By Theorem III.9.9 in \cite{hartshorneAG}, $\Psi_{\xi,t}$ is flat if and only if every scheme-theoretic fiber 
\begin{align*}
\Psi_{\xi,t}^{-1}(u) = \Proj \left((R[t]/J_{\xi,t}) \otimes_{\EE[t]} \kappa(u) \right),
\end{align*}
viewed as a closed subscheme of the $n$-dimensional projective space $\PP^n_{\kappa(u)}$ over the residue class field $\kappa(u)$ of $u \in \Spec \left(\EE[t]\right)$, has the same Hilbert polynomial. As $\EE$ is algebraically closed, there are three distinguished types of fibers $\Psi_{\xi,t}^{-1}(u)$ that we need to examine, corresponding to $u$ being 1) the generic point of $\Spec(\EE[t])$, 2) the origin, and 3) an $\EE$-rational point of $\Spec \left(\EE[t]\right)$ other than the origin. 

When $u$ is the generic point of $\Spec(\EE[t])$, $\Psi_{\xi,t}^{-1}(u)$ is the closed subscheme of $\PP_{\EE(t)}^n$ defined by the product ideal $J_{\xi,\eta}$ associated to the subspace arrangement $\V_{\xi,\eta}$. When $u$ is the origin, $\Psi_{\xi,t}^{-1}(u)$ is the closed subscheme of $\PP_{\EE}^n$ defined by the product ideal $J_{\xi,0}$ associated to the subspace arrangement $\V_{\xi,0}$. When $u$ is an $\EE$-rational point of $\Spec(\EE[t])$ other than the origin, say corresponding to the prime ideal $(t-e)$ for some $0\neq e\in\EE$, then $\Psi_{\xi,t}^{-1}(u)$ is the closed subscheme of $\PP_{\EE}^n$ defined by the ideal of $R$ 
\[
J_{\xi,e}=\prod_{i=1}^{k}L_{\xi,e,i},
\qquad L_{\xi,e,i}:=
\begin{cases}
(\ell_{i,1},\ldots,\ell_{i,c-1},x_0+e\ell_{i,c}),&1\le i\le k',\\
(\ell_{i,1},\ldots,\ell_{i,c}),&k'<i\le k.
\end{cases}
\]
This is the product ideal associated to the subspace arrangement
\[
\V_{\xi,e}=\big([L_{\xi,e,i}]_1:1\le i\le k\big)
\]
of the vector space of linear forms of $R$. We will thus be done once we prove:

\begin{lemma} \label{lem:J-Betti}
All rank functions ${\rk}_{\V_{\xi,\eta}}^*$, ${\rk}_{\V_{\xi,0}}^*$ and ${\rk}_{\V_{\xi,e}}^*$ coincide. In particular, the ideals $J_{\xi,\eta}$, $J_{\xi,0}$ and $J_{\xi,e}$ share the same Betti numbers and thus the same Hilbert polynomial. 
\end{lemma}
\begin{proof}
That ${\rk}_{\V_{\xi,\eta}}^*$ and ${\rk}_{\V_{\xi,0}}^*$ coincide, follows from
Lemmas \ref{lem:rank*-Vt} and \ref{lem:rank*-V0}. 

Fix any nonempty $A\subseteq[k]$, and let $M_A$ be an $(n+1)\times c|A|$ matrix that contains in its columns the coefficients with respect to $x_0,\ldots,x_n$ of the generators of the $L_{\xi,e,i}$'s for $i\in A$, ordered as follows. For $i \in A_{\le k'}$, the $i$th column of $M_A$ contains the coefficients of $x_0+t\ell_{i,c}$; we index this column by the pair of integers $(i,c)$. The remaining columns of $M_A$ contain the coefficients of the $\ell_{i,q}$'s for $i\in A$ and $1\le q\le c-1$, and of the $\ell_{i,c}$'s for $i\in A_{>k'}$, and are similarly doubly indexed by $(i,q)$ and $(i,c)$, respectively. It will be convenient to define $\mathfrak{D} = \{(i,c): \, i \in A_{\le k'} \}$. 

We will argue that any two distinct maximal minors of $M_A$, viewed as polynomials in $\EE[t]$, have no common non-zero root. So let $\I_1,\I_2$ and $\J_1,\J_2$ be the row and column indexing sets of these minors; that is, the two minors are $\mu_s(t):=\det((M_A)_{\I_s,\J_s})$ with $s=1,2$, where $(M_A)_{\I_s,\J_s}$ is the submatrix of $M_A$ associated to rows indexed by $\I_s$ and columns indexed by $\J_s$. Suppose first that $0$, which by convention is the index of the top row of $M_{[k]}$ and contains the coefficients with respect to $x_0$, is not contained in $\I_s$. Then the column-submatrix $(M_A)_{\I_s,\J_s \cap \mathfrak{D}}$ of $(M_A)_{\I_s,\J_s}$ is the multiple by $t$ of a matrix whose entries are in $\EE$, while the rest of the entries of $(M_A)_{\I_s,\J_s}$ do not involve $t$. It follows that the multiplicity of zero as a root of $\mu_s(t)$ coincides with the degree of $\mu_s(t)$; in particular $\mu_s(t)$ has no non-zero roots. We may thus assume in the sequel that $0 \in \I_1\cap\I_2$. 

If $\J_s \cap \mathfrak{D} = \emptyset$, then $\mu_s(t)$ is a non-zero constant of $\EE[t]$; hence we may further assume that both $\J_1 \cap \mathfrak{D}$ and $\J_2 \cap \mathfrak{D}$ are non-empty. Let us write $\I_1=\{0<p_2<\cdots<p_r\}$ and $\J_1 = \{a_1,\ldots,a_u,b_1,\ldots,b_v\}$, where $a_h=(i_h,c) \in \mathfrak{D}$, $b_h=(s_h,q_h) \notin \mathfrak{D}$, and $u+v=r$ (note $u>0$). Then, up to a reordering columns,
\[
(M_A)_{\I_1,\J_1}=
\begin{bmatrix}
1+t\xi_{i_1,0,c}&\cdots&1+t\xi_{i_u,0,c}&\xi_{s_1,0,q_1}&\cdots&\xi_{s_v,0,q_v}\\
t\xi_{i_1,p_2,c}&\cdots&t\xi_{i_u,p_2,c}&\xi_{s_1,p_2,q_1}&\cdots&\xi_{s_v,p_2,q_v}\\
\vdots&&\vdots&\vdots&&\vdots\\
t\xi_{i_1,p_r,c}&\cdots&t\xi_{i_u,p_r,c}&\xi_{s_1,p_r,q_1}&\cdots&\xi_{s_v,p_r,q_v}
\end{bmatrix}.
\]
One immediately sees, by expanding along the top row, that
\[
\mu_1(t)=t^{u-1}(f_1+tg_1),
\]
where $g_1$ is the determinant of the matrix 
\[
G_1=
\begin{bmatrix}
\xi_{i_1,0,c}&\cdots&\xi_{i_u,0,c}&\xi_{s_1,0,q_1}&\cdots&\xi_{s_v,0,q_v}\\
\xi_{i_1,p_2,c}&\cdots&\xi_{i_u,p_2,c}&\xi_{s_1,p_2,q_1}&\cdots&\xi_{s_v,p_2,q_v}\\
\vdots&&\vdots&\vdots&&\vdots\\
\xi_{i_1,p_r,c}&\cdots&\xi_{i_u,p_r,c}&\xi_{s_1,p_r,q_1}&\cdots&\xi_{s_v,p_r,q_v}
\end{bmatrix}, \, \, \, \text{and}
\]
\[
f_1=\sum_{h=1}^u(-1)^{1+h}\det \Big(G_1^{\widehat{1},\widehat{h}}\Big),
\]
where $G_1^{\widehat{1},\widehat{h}}$ denotes the matrix obtained from $G_1$ by deleting its first row and $h$th column. As $f_1$ and $g_1$ are non-zero polynomials in the variables $\xi_{i,p,q}$ that appear in $G_1$, $\mu_1(t)$ is of degree $u$ having zero as a root with multiplicity $u-1$ and a non-zero root $\mathfrak r_1=-f_1/g_1\in\EE$. Note that $g_1$ and $f_1$ are coprime, since $g_1$ is linear in the variables that appear in the first row of $G_1$, while $f_1$ does not involve any of those variables. Note also that substituting $t$ with $\mathfrak{r}_1$ in $(M_A)_{\I_1,\J_1}$ yields a matrix $(M_A)_{\I_1,\J_1}|_{\mathfrak{r}_1}$ of rank $u-1$, as can be seen, for instance, by observing that its row-submatrix indexed by $\I_1 \setminus \{0\}$ has rank $u-1$.

Now, if $\I_1\neq\I_2$, there is some $p \in\I_1\setminus\I_2$ such that both $g_1$ and $f_1$ are linear forms in the variables $\xi_{i,p,q}$ with $(i,q)\in\J_1$, while $\mathfrak r_2$ does not involve any of these variables; hence $\mathfrak r_1$ and $\mathfrak r_2$ are distinct elements of $\EE$. We may thus assume that $\I_1=\I_2$, whence necessarily $\J_1\neq\J_2$. Hence there exists $\beta=(i,q)\in\J_1\setminus\J_2$ such that both $g_1$ and $f_1$ are linear forms in the $\xi_{i,p,q}$'s with $p \in \I_1$, while $\mathfrak r_2$ does not involve these variables at all. This again implies that $\mathfrak r_1$ and $\mathfrak r_2$ are distinct elements of $\EE$.

If $M_A$ is not a square matrix, then it must have full rank, since it possesses at least two maximal minors, which by what we have established can not vanish simultaneously (recall that $e \neq 0$). So if $M_A$ is not square, equivalently if $c|A| \neq n+1$, we have $$\rk(M_A) = \min\{n+1,c|A|\} = \min\left\{n+1,\sum_{i \in A} \dim_\EE [L_{\xi,e,i}]_1\right\}.$$ 

\noindent This proves that the subspace arrangement $\V_{\xi,e}$ satisfies the linearly general condition for every $A \subseteq [k]$ for which $c|A| \neq n+1$. If on the other hand $c|A| = n+1$, then $\V_{\xi,e}$ fails the linearly general condition on the set $A$ if and only if $e$ is the unique non-zero root $\mathfrak{r}$ of $\det(M_A)$. As we established above, in that case $\rk(M_A) = n = c|A|-1$.

Let us now show that ${\rk}_{\V_{\xi,e}}^*$ agrees with ${\rk}_{\V_{\xi,\eta}}^*$. If $\V_{\xi,e}$ is linearly general, this is immediate, since the constituent subspaces of both subspace arrangements $\V_{\xi,e}$ and $\V_{\xi,\eta}$ are $c$-dimensional. So suppose that $\V_{\xi,e}$ is not linearly general. Then there is an $A^\dagger \subseteq [k]$ with $c|A^\dagger| = n+1$, such that 
\begin{align*}
{\rk}_{\V_{\xi,e}}(A)=
\begin{cases}
c|A|-1,&A=A^{\dagger},\\
\min\{n+1,c|A|\},&A\neq A^{\dagger}.
\end{cases}
\end{align*}

\noindent As in the proof of Lemma \ref{lem:rank*-Vt}, we have ${\rk}_{\V_{\xi,e}}^*(A)\le\min\{(c-1)|A|,n\}$, and we may also assume that ${\rk}_{\V_{\xi,e}}^*(A)<n$, so that ${\rk}_{\V_{\xi,e}}(A_\alpha)\le n$ for every $\alpha\in[s]$, where
\[
{\rk}_{\V_{\xi,e}}^*(A)=\sum_{\alpha\in[s]}{\rk}_{\V_{\xi,e}}(A_\alpha)-s.
\]
If $A_\alpha\neq A^{\dagger}$ for every $\alpha\in[s]$, then the right-hand side is bounded from below by $(c-1)|A|$, for the same reason as in the proof of Lemma \ref{lem:rank*-Vt}, so that the claimed equality holds. Hence suppose $A_1=A^{\dagger}$. Then
\[
{\rk}_{\V_{\xi,e}}(A_1)-1=c|A_1|-2\ge(c-1)|A_1|,
\]
because necessarily $|A^{\dagger}|\ge2$, as $c\le n$. In summary,
\begin{align*}
{\rk}_{\V_{\xi,e}}^*(A)
&=\sum_{\alpha\in[s]}{\rk}_{\V_{\xi,e}}(A_\alpha)-s\\
&=(c|A_1|-2)+\sum_{2\le\alpha\le s}(c|A_\alpha|-1)\\
&\ge(c-1)|A_1|+\sum_{2\le\alpha\le s}(c-1)|A_\alpha|=(c-1)|A|.
\end{align*}
Hence ${\rk}_{\V_{\xi,e}}^*(A)=\min\{(c-1)|A|,n\}$, which coincides with ${\rk}_{\V_{\xi,\eta}}^*(A)$, by Lemma \ref{lem:rank*-Vt}. 

Now, by Proposition \ref{prp:Betti}, the Betti numbers of $J_{\xi,\eta}$, $J_{\xi,0}$ and $J_{\xi,e}$ are fully determined in terms of ${\rk}_{\V_{\xi,\eta}}^*$, ${\rk}_{\V_{\xi,0}}^*$ and ${\rk}_{\V_{\xi,e}}^*$, respectively. It thus follows that the ideals $J_{\xi,\eta}$, $J_{\xi,0}$ and $J_{\xi,e}$ have the same Betti numbers, and thus the same Hilbert function and Hilbert polynomial.
\end{proof}

\subsubsection{Second proof of flatness via primary decomposition of $J_{\xi,t}$} \label{subsubsection:flat-family-second-proof}

\emph{\underline{2nd Proof of Lemma \ref{lem:flat-family}.}} We will prove that the ring homomorphism $\Phi_{\xi,t}: \EE[t] \rightarrow R[t] / J_{\xi,t}$ is flat, from which the statement will follow immediately. As $\EE[t]$ is a principal ideal domain, the flatness of $\Phi_{\xi,t}$ is equivalent to $R[t] / J_{\xi,t}$ being torsion-free as an $\EE[t]$-module. This latter property will follow after explicitly describing a primary decomposition of $J_{\xi,t}$, which we do in the rest of this proof. 

Proceeding in slightly bigger generality, we let $m' \le m$ be non-negative integers, and for $1\le i \le m, \, 0\le p\le n, \, 1\le q \le c$ we let $\xi_{i,p,q}$ be algebraically independent elements over $\KK$ contained in an overfield $\mathbb{L}$ of $\KK$. With $R[t] = \LL[x_0,\dots,x_n][t]$, define
\begin{align*}
\ell_{i,q} & =\xi_{i,0,q}x_0+\cdots+\xi_{i,n,q}x_n,
\qquad (1\le i\le m, 1\le q\le c) \\
L_i &=
\begin{cases}
(\ell_{i,1},\ldots,\ell_{i,c-1},x_0+t\ell_{i,c}),&\text{if } 1\le i\le m',\\
(\ell_{i,1},\ldots,\ell_{i,c}),&\text{if } m'<i\le m,
\end{cases} 
\end{align*} and consider the product and intersection ideals in $R[t]$
\begin{align*}
J :=\prod_{1\le i\le m}L_i, \quad 
I :=\bigcap_{1\le i\le m}L_i.
\end{align*}

The next two propositions establish a primary decomposition of $J$.

\begin{proposition} \label{prp:J-cap=prod}
Suppose $n\ge c\ge2$ and $(c-1)m<n$. Then $J=I$.
\end{proposition}
\begin{proof}
If $m=1$, the statement is trivial, so suppose $m>1$. We induct on $m' \ge 0$. When $m'=0$, the generators of the ideals $L_i$, $1 \le i \le m$ do not involve the indeterminate $t$. As such, they are extensions of ideals of linear forms of $R$, associated to a linearly general subspace arrangement. Hence the statement follows from Proposition \ref{prp:J-saturated} and the flatness of $R \rightarrow R[t]$ (which allows the commutation between intersection and extension of ideals).

Assume $m'>0$. Setting 
\[J' :=\prod_{m'<i\le m}L_i, \quad I' :=\bigcap_{m'<i\le m}L_i,\] the induction hypothesis gives
\[
J_{m'}:=J'\prod_{i<m'}L_i
=I'\cap\bigcap_{i<m'}L_i=:I_{m'},
\] where $J_{m'}$ and $I_{m'}$ are the product and intersection of all ideals excluding the ideal $L_{m'}$. We claim that the generators $\ell_{m',1},\ldots,\ell_{m',c-1},x_0+t\ell_{m',c}$ of $L_{m'}$ form an $R[t]/J_{m'}$-sequence. 

As $J_{m'} = I_{m'}$ and $I_{m'}$ is the intersection of the prime ideals $L_i$ with $i \neq m'$, we have that $\ell_{m',1}$ is $R[t]/J_{m'}$-regular if and only if $\ell_{m',1}$ does not belong to any $L_i$ with $i \neq m'$. For the sake of a contradiction, suppose otherwise, and suppose first that $i<m'$. As all $\ell$'s have degree 1 in the $x$'s, there must exist $a_q(t),\, b(t)\in\LL[t]$ such that 
\[
\ell_{m',1}=\sum_{q=1}^{c-1}a_q(t)\ell_{i,q}
+b(t)(x_0+t\ell_{i,c}). \] Writing this in matrix form, we equivalently have
\[
\begin{bmatrix}
\xi_{m',0,1} \\
\xi_{m',1,1} \\
\vdots \\
\xi_{m',n,1} 
\end{bmatrix} 
=
\begin{bmatrix}
\xi_{i,0,1} & \cdots & \xi_{i,0,c-1} & 1+t\xi_{i,0,c} \\
\xi_{i,1,1} & \cdots & \xi_{i,1,c-1} & t\xi_{i,1,c} \\
\vdots &  & \vdots & \vdots \\
\xi_{i,n,1} & \cdots & \xi_{i,n,c-1} & t\xi_{i,n,c}
\end{bmatrix}
\begin{bmatrix}
a_1(t) \\
\vdots \\
a_{c-1}(t) \\
b(t)
\end{bmatrix}
\] Evaluating at $t=0$, we obtain 
\[
\begin{bmatrix}
\xi_{m',0,1} \\
\xi_{m',1,1} \\
\vdots \\
\xi_{m',n,1} 
\end{bmatrix} 
=
\begin{bmatrix}
\xi_{i,0,1} & \cdots & \xi_{i,0,c-1} & 1 \\
\xi_{i,1,1} & \cdots & \xi_{i,1,c-1} & 0 \\
\vdots &  & \vdots & \vdots \\
\xi_{i,n,1} & \cdots & \xi_{i,n,c-1} & 0
\end{bmatrix}
\begin{bmatrix}
a_1(0) \\
\vdots \\
a_{c-1}(0) \\
b(0)
\end{bmatrix}. 
\] This is an $(n+1) \times c$ linear system of equations over the field $\LL$, which in fact is overdetermined, i.e. $n+1 > c$, as one verifies from the standing assumptions $m \ge 2, \, n \ge c \ge 2, \, (c-1)m<n$. Consequently, we may extract from it two $c \times c$ linear systems of equations
\begin{align*}
\begin{bmatrix}
\xi_{m',0,1} \\
\xi_{m',1,1} \\
\vdots \\
\xi_{m',c-1,1} 
\end{bmatrix} 
& =
\begin{bmatrix}
\xi_{i,0,1} & \cdots & \xi_{i,0,c-1} & 1 \\
\xi_{i,1,1} & \cdots & \xi_{i,1,c-1} & 0 \\
\vdots &  & \vdots & \vdots \\
\xi_{i,c-1,1} & \cdots & \xi_{i,c-1,c-1} & 0
\end{bmatrix}
\begin{bmatrix}
a_1(0) \\
\vdots \\
a_{c-1}(0) \\
b(0)
\end{bmatrix}, \quad \text{and} \\
\begin{bmatrix}
\xi_{m',0,1} \\
\xi_{m',2,1} \\
\vdots \\
\xi_{m',c,1} 
\end{bmatrix} 
& =
\begin{bmatrix}
\xi_{i,0,1} & \cdots & \xi_{i,0,c-1} & 1 \\
\xi_{i,2,1} & \cdots & \xi_{i,2,c-1} & 0 \\
\vdots &  & \vdots & \vdots \\
\xi_{i,c,1} & \cdots & \xi_{i,c,c-1} & 0
\end{bmatrix}
\begin{bmatrix}
a_1(0) \\
\vdots \\
a_{c-1}(0) \\
b(0)
\end{bmatrix}.
\end{align*} The algebraic independence of the $\xi$'s implies that both coefficient matrices are invertible, yielding the relation
\[
\begin{bmatrix}
\xi_{i,0,1} & \cdots & \xi_{i,0,c-1} & 1 \\
\xi_{i,1,1} & \cdots & \xi_{i,1,c-1} & 0 \\
\vdots &  & \vdots & \vdots \\
\xi_{i,c-1,1} & \cdots & \xi_{i,c-1,c-1} & 0
\end{bmatrix}^{-1}
\begin{bmatrix}
\xi_{m',0,1} \\
\xi_{m',1,1} \\
\vdots \\
\xi_{m',c-1,1} 
\end{bmatrix} 
= 
\begin{bmatrix}
\xi_{i,0,1} & \cdots & \xi_{i,0,c-1} & 1 \\
\xi_{i,2,1} & \cdots & \xi_{i,2,c-1} & 0 \\
\vdots &  & \vdots & \vdots \\
\xi_{i,c,1} & \cdots & \xi_{i,c,c-1} & 0
\end{bmatrix}^{-1}
\begin{bmatrix}
\xi_{m',0,1} \\
\xi_{m',2,1} \\
\vdots \\
\xi_{m',c,1} 
\end{bmatrix} ,
\] 
which in turn is readily seen to contradict the said algebraic independence. This concludes the proof that $\ell_{m',1}$ is $R[t]/J_{m'}$-regular, with the remark that $i>m'$, the same argument leads to the contradiction
\[
\begin{bmatrix}
\xi_{i,0,1} & \cdots & \xi_{i,0,c-1} & \xi_{i,0,c} \\
\xi_{i,1,1} & \cdots & \xi_{i,1,c-1} & \xi_{i,1,c} \\
\vdots &  & \vdots & \vdots \\
\xi_{i,c-1,1} & \cdots & \xi_{i,c-1,c-1} & \xi_{i,c-1,c}
\end{bmatrix}^{-1}
\begin{bmatrix}
\xi_{m',0,1} \\
\xi_{m',1,1} \\
\vdots \\
\xi_{m',c-1,1} 
\end{bmatrix} 
= 
\begin{bmatrix}
\xi_{i,0,1} & \cdots & \xi_{i,0,c-1} & \xi_{i,0,c} \\
\xi_{i,2,1} & \cdots & \xi_{i,2,c-1} & \xi_{i,2,c} \\
\vdots &  & \vdots & \vdots \\
\xi_{i,c,1} & \cdots & \xi_{i,c,c-1} & \xi_{i,c,c}
\end{bmatrix}^{-1}
\begin{bmatrix}
\xi_{m',0,1} \\
\xi_{m',2,1} \\
\vdots \\
\xi_{m',c,1} 
\end{bmatrix} .
\] 

That $\ell_{m',h+1}$ is $R[t]/\big(J_{m'}+(\ell_{m',1},\dots,\ell_{m',h})\big)$-regular
when $1 \le h \le c-2$ will follow by an identical argument and the induction hypothesis on $m$, once we identify a convenient $\LL$-algebra isomorphism 
\[\varphi_h: R[t] / (\ell_{m',1},\dots,\ell_{m',h}) \stackrel{\sim}{\rightarrow}  \LL[x_0,\dots,x_{n-h},t]. \] We first define a map $R[t] \rightarrow \LL[x_0,\dots,x_{n-h},t]$ over $\LL$ that leaves 
$x_0,\dots,x_{n-h}$ fixed and
\[
\begin{pmatrix}x_{n-h+1}\\\vdots\\x_n\end{pmatrix} \mapsto
-B_h^{-1}
\begin{pmatrix}
\xi_{m',0,1}x_0+\cdots+\xi_{m',n-h,1}x_{n-h}\\
\vdots \hspace{0.8cm}\\
\xi_{m',0,h}x_0+\cdots+\xi_{m',n-h,h}x_{n-h}
\end{pmatrix},
\] where $B_h$ is the $h \times h$ matrix defined as $B_h:=\big(\xi_{m',n-h+b,a}\big)_{1\le a,b\le h}$. Observe that $\ell_{m',1},\dots,\ell_{m',h}$ are by construction in the kernel of this map, and in fact the required isomorphism $\varphi_h$ is the induced map on the quotient $R[t]/(\ell_{m',1},\dots,\ell_{m',h})$.

For either $i \ne m'$, or $i = m'$ and $q>h$, we have 
\[\varphi_{h}(\ell_{i,q})=\zeta_{i,0,q}x_0+\cdots+\zeta_{i,n-h,q}x_{n-h}, \quad \text{with}\]
\[
\zeta_{i,p,q}=\xi_{i,p,q}
-\begin{pmatrix}\xi_{i,n-h+1,q}&\cdots&\xi_{i,n,q}\end{pmatrix}
B_h^{-1}
\begin{pmatrix}\xi_{m',p,1}\\\vdots\\\xi_{m',p,h}\end{pmatrix}.
\] Moreover, for $i\ne m'$ we have that $\varphi_{h}(L_i)$ is generated by
\[
\begin{cases}
\varphi_{h}(\ell_{i,1}),\ldots,\varphi_{h}(\ell_{i,c-1}),x_0+t\varphi_{h}(\ell_{i,c}),&\text{if } i<m',\\
\varphi_{h}(\ell_{i,1}),\ldots,\varphi_{h}(\ell_{i,c}),&\text{if } i>m'.
\end{cases}
\qquad
\]
Now, one observes directly that the $\zeta_{i,p,q}$'s are algebraically independent over $\KK$. Also, the hypothesis $(c-1)m<n$ together with the assumptions $m \ge 2$ and $h \le c-1$, imply $(c-1)(m-1)<n-h+1$ and $n-h+1\ge c$. Hence, the induction hypothesis applies to give
\[
\varphi_{h}(J_{m'})
=\prod_{i\ne m'}\varphi_{h}(L_i)
=\bigcap_{i\ne m'}\varphi_{h}(L_i), \quad \quad (1 \le h \le c-1).
\] At this point, an application of the same argument as above shows that $\ell_{m',h+1}$ is regular on $R[t]/\big(J_{m'}+(\ell_{m',1},\dots,\ell_{m',h})\big)$ when $1 \le h \le c-2$.

Next, we must show that $\varphi_{c-1}(x_0+t\ell_{m',c})$ is regular on $R[t]/\big(J_{m'}+(\ell_{m',1},\dots,\ell_{m',c-1})\big)$. For this, as $\varphi_{c-1}(J_{m'}) = \bigcap_{i\ne m'}\varphi_{c-1}(L_i)$, it suffices to show that $\varphi_{c-1}(x_0+t\ell_{m',c})$ does not belong to any $\varphi_{c-1}(L_i)$ for $i \neq m'$. On the contrary, suppose that $\varphi_{c-1}(x_0+t\ell_{m',c}) \in \varphi_{c-1}(L_i)$ for some $i \neq m'$. Then as before, there exist $a_q(t), \, b(t) \in \LL[t]$ such that if $i <m'$ 
\[
\begin{bmatrix}
1+t\zeta_{m',0,c} \\
t\zeta_{m',1,c} \\
\vdots \\
t\zeta_{m',n-c+1,c} 
\end{bmatrix} 
=
\begin{bmatrix}
\zeta_{i,0,1} & \cdots & \zeta_{i,0,c-1} & 1+t \zeta_{i,0,c} \\
\zeta_{i,1,1} & \cdots & \zeta_{i,1,c-1} & t \zeta_{i,1,c} \\
\vdots &  & \vdots & \vdots \\
\zeta_{i,n-c+1,1} & \cdots & \zeta_{i,n-c+1,c-1} & t \zeta_{i,n-c+1,c}
\end{bmatrix}
\begin{bmatrix}
a_1(t) \\
\vdots \\
a_{c-1}(t) \\
b(t)
\end{bmatrix}, \]
or if $i > m'$
\[
\begin{bmatrix}
1+t\zeta_{m',0,c} \\
t\zeta_{m',1,c} \\
\vdots \\
t\zeta_{m',n-c+1,c} 
\end{bmatrix} 
=
\begin{bmatrix}
\zeta_{i,0,1} & \cdots & \zeta_{i,0,c-1} & \zeta_{i,0,c} \\
\zeta_{i,1,1} & \cdots & \zeta_{i,1,c-1} & \zeta_{i,1,c} \\
\vdots &  & \vdots & \vdots \\
\zeta_{i,n-c+1,1} & \cdots & \zeta_{i,n-c+1,c-1} & \zeta_{i,n-c+1,c}
\end{bmatrix}
\begin{bmatrix}
a_1(t) \\
\vdots \\
a_{c-1}(t) \\
b(t)
\end{bmatrix}.
\] Regardless, substituting $t$ with $1$, yields an overdetermined system of linear equations, which, arguing as above, violates the algebraic independence of the $\zeta$'s. 

We have proved that $L_{m'}$ is generated by an $R[t]/J_{m'}$-sequence. Hence,
\begin{align*}
\frac{J_{m'}\cap L_{m'}}{J_{m'}L_{m'}}
={\Tor}_1^{R[t]}\left(\frac{R[t]}{J_{m'}},\frac{R[t]}{L_{m'}}\right)=0.
\end{align*}
Consequently,
\begin{align*}
J=J_{m'}L_{m'}
=J_{m'}\cap L_{m'}
=I_{m'}\cap L_{m'}=I,
\end{align*}
where the first and fourth equalities are by definition, the second equality is by the vanishing of Tor that we just showed, and the third equality is by the induction hypothesis on $m'$.
\end{proof}

Denote by $\mf_{R[t]}$ the ideal of $R[t]$ generated by $x_0,\ldots,x_n$.

\begin{proposition} \label{prp:Jj-j>=n}
Suppose $n+1\ge c\ge2$ and $(c-1)m\ge n$. Then $J=I\cap\mf_{R[t]}^m$.
\end{proposition}
\begin{proof}
We adopt the ingenious idea of the proof of Lemma 3.2 in \cite{ConcaHerzog2003} (this is still nontrivial, as the coefficients of the generators of the ideals of linear forms live in $\LL[t]$ when $m'>0$). 

If $m'=0$, then the $L_i$'s are extensions of ideals of linear forms of $R$ associated to a linearly general subspace arrangement; hence the statement follows from Proposition 3.4 in \cite{ConcaHerzog2003} and the flatness of $R\rightarrow R[t]$. So suppose $m'>0$. We induct on $n \ge c-1$. 

To argue for the base of the induction, suppose $n =  c-1$. Note always $J \subseteq I\cap\mf_{R[t]}^m$, so we will be done once we show that $J_{\mathfrak q}=I_{\mathfrak q}\cap \big(\mf_{R[t]}^m\big)_{\mathfrak q}$ for every prime ideal $\mathfrak q$ of $\LL[t]$. When $i> m'$ the $c \times c$ matrix $M_i = (\xi_{i,p,q})$, which records in its $q$th column the coefficients of the $q$th generator $\ell_{i,q}$ of $L_i$, is invertible, so that $L_i=\mf_{R[t]}$. When instead $i\le m'$, 
\[M_i = 
\begin{bmatrix}
\xi_{i,0,1} & \cdots & \xi_{i,0,c-1} & 1 + t \xi_{i,0,c} \\
\vdots &  & \vdots & \vdots \\
\xi_{i,n+1,1} & \cdots & \xi_{i,n+1,c-1} & t \xi_{i,n+1,c}. \\ 
\end{bmatrix} \]
Then $\det (M_i)=a_i t+b_i \in \LL[t]$ for some non-zero $a_i, \, b_i\in\LL$; set $\mathfrak r_i:=-b_i/a_i$. An even simpler argument as in \S \ref{subsubsection:flat-family-first-proof} shows that for $i <  i' \le m'$ we have $\mathfrak r_i \neq \mathfrak r_{i'}$. Fix a prime ideal $\mathfrak q\subset\LL[t]$.
If $t-\mathfrak{r}_i\notin\mathfrak q$, then $t-\mathfrak{r}_i$ is a unit in $\EE[t]_{\mathfrak q}$; hence $M_i$ is invertible over $\LL[t]_{\mathfrak q}$, and so $(L_i)_{\mathfrak q}=\big(\mf_{R[t]}\big)_{\mathfrak q}$. Thus, if $\mathfrak q$ contains none of the $t-\mathfrak{r}_i$'s, we have 
\[
J_{\mathfrak q}=\big(\mf_{R[t]}^m\big)_{\mathfrak q},\qquad
I_{\mathfrak q}=\big(\mf_{R[t]}\big)_{\mathfrak q},
\] and the statement is true. If on the other hand $t-\mathfrak{r}_i\in\mathfrak q$,  then $\mathfrak q$ contains no other $t-\mathfrak{r}_{i'}$ for $i' \neq i$, since $\mathfrak r_i \neq \mathfrak r_{i'}$. Hence $(L_{i'})_{\mathfrak q} = (\mf_{R[t]})_{\mathfrak q}$ for every $i' \neq i$, and the claimed equality becomes
\[J_{\mathfrak q} = \big(L_i \mf_{R[t]}^{m-1}\big)_{\mathfrak q} = \big(L_i \cap \mf_{R[t]}^{m}\big)_{\mathfrak q} = I_{\mathfrak q}.\]
But now this is true, because $(L_i)_{\mathfrak q}$ is generated in degree one, both ideals $\big(L_i \mf_{R[t]}^{m-1}\big)_{\mathfrak q}$ and $\big(L_i \cap \mf_{R[t]}^{m}\big)_{\mathfrak q}$ are zero in degrees below $m$, while for every $d \ge m$
\[
\big[\big(L\mf_{R[t]}^{m-1}\big)_{\mathfrak q}\big]_d=[L_{\mathfrak q}]_d
=\big[\big(L\cap\mf_{R[t]}^m\big)_{\mathfrak q}\big]_d.
\]

Next, we argue for the induction step on $n$ with $n\ge c$. We induct on $m$. For any $i\in[m]$ set
\begin{align*}
J_{\hat i}:=\prod_{i' \in[m]\setminus\{i\}}L_{i'}.
\end{align*} 

\noindent For the base of the induction on $m$, we have that $m$ is minimal such that $(c-1)m \ge n$. Hence, $(c-1) (m-1) < n$. As $n \ge c \ge 2$, Proposition \ref{prp:J-cap=prod} gives 
\[J_{\hat i}= \displaystyle\bigcap_{i' \ne i}L_{i'}. \]

\noindent Hence, it will suffice to prove that (the crucial inclusion is $\supseteq$)
\begin{align*}
J=J_{\hat1}\cap\cdots\cap J_{\hat m}\cap\mf_{R[t]}^m.
\end{align*}

Consider the linear form $x_n$; we claim that $x_n \not\in L_i$ for any $i \in [m]$. On the contrary, suppose that $x \in L_i$ for some $i \in [m]$. If $i > m'$, then the relation $x_n \in L_i$ implies the existence of $a_1,\dots,a_c \in \LL$ such that 
\[ \begin{bmatrix}
0 \\
\vdots \\
0 \\
1
\end{bmatrix}
=
\begin{bmatrix}
\xi_{i,0,1} & \cdots & \xi_{i,0,c} \\
\vdots &  & \vdots \\
\xi_{i,n-1,1} & \cdots & \xi_{i,n-1,c} \\
\xi_{i,n,1} & \cdots & \xi_{i,n,c}
\end{bmatrix}
\begin{bmatrix}
a_1 \\
\vdots \\
a_c
\end{bmatrix}.
\]

\noindent This is an $(n+1) \times c$ linear system of equations over the field $\LL$. Note that the column-vector $[a_1,\dots,a_c]^\top$ lies in the right-nullspace of the top $n \times c$ submatrix of the coefficient matrix. As  $n+1>c$, this submatrix is a tall matrix, which must have rank $c$ because the algebraic independence of the $\xi$'s forces all of its maximal minors to be non-zero elements of $\LL$. Hence all $a_q$'s are zero, which however contradicts the last equation of the system. If on the other hand $i \le m'$, the relation $x_n \in L_i$ implies
\[ \begin{bmatrix}
0 \\
0 \\
\vdots \\
0 \\
1
\end{bmatrix}
=
\begin{bmatrix}
\xi_{i,0,1} & \cdots & \xi_{i,0,c-1} & 1+t \xi_{i,0,c} \\
\xi_{i,1,1} & \cdots & \xi_{i,1,c-1} & t \xi_{i,1,c} \\
\vdots &      & \vdots & \vdots \\
\xi_{i,n-1,1} & \cdots & \xi_{i,n-1,c-1} & t\xi_{i,n-1,c} \\
\xi_{i,n,1} & \cdots & \xi_{i,n,c-1} & t\xi_{i,n,c}
\end{bmatrix}
\begin{bmatrix}
a_1(t) \\
a_2(t) \\
\vdots \\
a_c(t)
\end{bmatrix},
\] for $a_q(t) \in \LL[t]$. Replacing $t$ with zero, a similar argument indicates a contradiction.

We also have $x_n\in\sum_{i=1}^{m}L_i$, since we claim this sum equals $\mf_{R[t]}$. Indeed, write 
\begin{align*}
\sum_{i=1}^{m}L_i & =K_1R[t]+K_2, \quad \text{with} \\
K_1 & :=(\ell_{i,q}:i\in[m],\ 1\le q<c)+(\ell_{i,c}:m'<i\le m)\subset R, \\
K_2 &:=(x_0+t\ell_{i,c}:i\in[m']).
\end{align*}
If $(c-1)m+(m-m')\ge n+1$, then $K_1=\mf_R$, and the claim follows because $\mf_{R[t]} = \mf_{R}R[t]$. Otherwise, since $(c-1)m\ge n$, necessarily $(c-1)m=n$ and $m=m'$. It follows that $R/K_1\cong\LL[z]$. Write $az$ and $b_i z$ for the images of $x_0$ and $\ell_{i,c}$ in $\LL[z]$, respectively. With similar linear algebra arguments as above one verifies that $a$ and all $b_i$'s are non-zero, and that $i \neq i'$ implies $b_{i} \ne b_{i'}$. Now, the image of the ideal $K_2$ in $R[t] / K_1R[t] = \LL[t][z]$ contains the element
\[
b_2 \overline{(x_0+t\ell_{1,c})}-b_1\overline{(x_0+t\ell_{2,c})}  = b_2(a+tb_1)z-b_1(a+tb_2)z=a(b_2-b_1)z. \]
As $m=m'\ge2$, we have that $a(b_2-b_1)$ is an invertible element of $\LL$; consequently, the image of $K_2$ in $R[t] / K_1R[t]$ generates the class of $\mf_{R[t]}$, and the claim is proved.

Let us use the bar notation to indicate modulo $x_n$. We have $\overline R[t]=R[t]/(x_n) = \LL[t][x_0,\ldots,x_{n-1}]$. The coefficients of the $\overline\ell_{i,q}$'s are therefore algebraically independent, and the induction hypothesis on $n$ gives the following equality of ideals in $\overline R[t]$:
\begin{align*}
\overline J=\overline J_{\hat1}\cap\cdots\cap\overline J_{\hat m}\cap\mf_{\overline R[t]}^m.
\end{align*}

Let $f$ be a homogeneous element of $R[t]$ of degree at least $m$ that belongs to every $J_{\hat i}$; that is, $f\in J_{\hat1}\cap\cdots\cap J_{\hat m}\cap\mf_{R[t]}^m$. By the equality in the previous paragraph we have $\overline f\in\overline J$, so that $f=g+x_nf'$, with $g\in J$ and $f'$ homogeneous of degree at least $m-1$. It follows that $x_nf'\in J_{\hat i}$ for every $i\in[m]$. As $x_n\notin L_i$ for any $i$ and the degree of $f'$ is at least $m-1$, the aforementioned primary decomposition $J_{\hat i}= \displaystyle\bigcap_{i' \ne i}L_{i'}$ furnishes $f'\in J_{\hat i}$ for every $i\in[m]$. As $x_n\in\sum_iL_i$, write $x_n=\sum_i u_i$ with $u_i\in L_i$. This yields $u_if'\in L_iJ_{\hat i}=J$ for every $i$, so $x_nf'\in J$, and thus $f\in J$. This completes the proof of the base of the induction on $m$. For the induction step on $m$, the argument is identical, except that one uses the decomposition 
\[J_{\hat i}= \displaystyle\bigcap_{i' \ne i}L_{i'} \cap \mf_{R[t]}^{m-1},\] which holds by the induction hypothesis on $m$.
\end{proof} 

To complete the proof of Lemma \ref{lem:flat-family} based on Propositions~\ref{prp:J-cap=prod} and~\ref{prp:Jj-j>=n}, note that if $\mathfrak{P}$ is an associated prime of $R[t] / J$, then either $\mathfrak{P} = L_i$ for some $i \in [m]$, or $\mathfrak{P} = \mathfrak{m}_{R[t]}$. In neither case does $\mathfrak{P}$ contain any non-zero element of $\LL[t]$, rendering $R[t]/J$ a torsion-free, and thus flat, $\LL[t]$-module.

\subsection{Returning to $S$} \label{subsection:Returning to S}

Quite generally, a set of generators for the intersection of a finite number of ideals in a polynomial ring can be computed via Gr\"obner bases and the Buchberger algorithm; see for instance \cite[p. 194]{Cox-Little-OShea}. In particular, this applies to the intersection ideals 
\begin{align*}
I_{\xi,\eta}
& =\left(\bigcap_{i=1}^{k'}(\ell_{i,1},\ldots,\ell_{i,c-1},x_0+t\ell_{i,c})R(t)\right)
\cap\left(\bigcap_{k'<i\le k}(\ell_{i,1},\ldots,\ell_{i,c})R(t)\right), \\
I_{\xi,0} &=
\Bigg(\bigcap_{\substack{\emptyset\ne A \subseteq [k']\\   (c-1)|A|<n}}
\left(x_0,\ell_{i,q}:i\in A,\ 1\le q\le c-1\right)^{|A|}\Bigg)
\cap\left(\bigcap_{k'<i\le k}(\ell_{i,1},\ldots,\ell_{i,c})\right),
\end{align*} of $R(t)$ and $R$ respectively. Hence, replacing in the computed generators all parameters $\xi_{i,p,q}$ and $t$ with general values in $\KK$, will furnish generators for the ideals of $S$
\begin{align*}
I
& =\left(\bigcap_{i=1}^{k'}(f_{i,1},\ldots,f_{i,c-1},x_0+\varepsilon f_{i,c})\right)
\cap\left(\bigcap_{k'<i\le k}(f_{i,1},\ldots,f_{i,c})\right), \\
Q &=
\Bigg(\bigcap_{A \subseteq [k']: \, (c-1)|A|<n}
\left(x_0,f_{i,q}:i\in A,\ 1\le q\le c-1\right)^{|A|}\Bigg)
\cap\left(\bigcap_{k'<i\le k}(f_{i,1},\ldots,f_{i,c})\right),
\end{align*} where the $f_{i,q}$'s are general linear forms of $S$ and $\varepsilon$ a general element of $\KK$. It follows that $x_0 + \varepsilon f_{i,c}$ is a general linear form of $S$, and so $I = I_X$. 

Furthermore, the Castelnuovo-Mumford regularity of a polynomially parametrized homogeneous ideal (such as $I_{\xi,t}$ and $I_{\xi,0}$; the parameters here being $\xi$ and $t$) coincides with the regularity of the ideal obtained by substituting the parameters with general values over the infinite ground field $\KK$. The argument for this is standard, using that i) the regularity can be read via graded local duality from the vanishing of the homology of the dual of the minimal graded free resolution of the ideal, and that ii) kernels and boundaries at each degree achieve constant vector space dimension over a non-empty open set of the parameter space.

Putting everything together and invoking Lemma \ref{lem:reg-c<=reg-0}, yields
\[
{\reg}_{R(t)}(I_{\xi,\eta}) = {\reg}_S(I_X)\le {\reg}_S(Q) = {\reg}_R(I_{\xi,0}).
\] The remainder of the proof is thus devoted to bounding the regularity of $Q$.

\subsection{Traces of residuals} \label{subsection:TracesResiduals}

We develop the machinery that will allow us to express the ideal
\begin{align*}
\left(\overline{Q:x_0^{q-1}}\right)^{\sat}: = \left(\frac{Q:x_0^{q-1}+(x_0)}{x_0}\right)^{\sat}
\end{align*} in a particularly convenient form for $1\le q\le k'$.

\begin{lemma} \label{lem:JKLc}
Let \(J\) and \(K\) be two homogeneous ideals of \(S\), and let \(L_q=(f_1,\ldots,f_q)\), where \(f_1,\ldots,f_q\) are general linear forms. we have 
\begin{align*}
(J \cap L_q + K)^{\sat} & = (J+K)^{\sat} \cap (L_q+K)^{\sat}, \\
\sat(J \cap L_q +K) &\le \max\left\{\sat(K+L_q), \, \reg(J+K)+1 \right\}.
\end{align*}
\end{lemma}
\begin{proof}
Tensoring the short exact sequence 
\begin{align*}
0 \rightarrow \frac{S}{J \cap L_q} \rightarrow \frac{S}{J} \oplus \frac{S}{L_q} \stackrel{\phi} \rightarrow \frac{S}{J+L_q} \rightarrow 0
\end{align*} with $S/K$ over $S$, we obtain the following exact sequence: 

\hspace{-0.5cm}
\begin{tikzcd}
{\Tor}_1^S\left(\frac{S}{J}\oplus \frac{S}{L_q},\frac{S}{K} \right)  \arrow[r, "\phi'"] \arrow[d, equal] & {\Tor}_1^S\left(\frac{S}{J+L_q},\frac{S}{K} \right) \arrow[d, equal] \arrow[r] & \frac{S}{J \cap L_q+K} \arrow[r] & \frac{S}{J+K} \oplus \frac{S}{L_q+K} \arrow[d] \\
\frac{J\cap K}{JK} \oplus \frac{L_q \cap K}{L_cK} \arrow[r,"\tilde{\sigma}"] &  \frac{(J+L_q)\cap K}{(J+L_q)K} & 0 & \arrow[l] \frac{S}{J+L_q+K}
\end{tikzcd}

As the map $\phi$ is induced by the inclusion of ideals $J$ and $L_q$ into the ideal $L_q+J$, so is the map $\phi'$, which can be identified with a map $\tilde{\sigma}$ as shown in the commutative diagram. We consider the composite map
\begin{align*}
\sigma: \frac{J\cap K}{JK} \hookrightarrow \frac{J\cap K}{JK} \oplus \frac{L_q \cap K}{L_cK} \stackrel{\tilde{\sigma}} \rightarrow \frac{(J+L_q)\cap K}{(J+L_q)K},
\end{align*} where the first arrow is the canonical inclusion. Arguing inductively, we can factor $\sigma$ as 
\begin{align*}
\sigma: \frac{J\cap K}{JK} \stackrel{\sigma_1}{\rightarrow} \frac{(J+L_1)\cap K}{(J+L_1)K} \stackrel{\sigma_2} {\rightarrow} \frac{(J+L_2)\cap K}{(J+L_2)K} \stackrel{\sigma_3}{\rightarrow} \cdots \stackrel{\sigma_q}{\rightarrow} \frac{(J+L_q)\cap K}{(J+L_q)K},
\end{align*} where $L_p = (f_1,\dots,f_p)$ for every $ p \in [q]$.

We now claim that for every 
\begin{align*}
d \ge \max \left\{\sat(J+K), \, \sat(J+L_1+K), \dots, \sat(J+L_{q-1}+K) \right\} +1
\end{align*} all $\sigma_p$'s are surjective on the degree-$d$ components. For this it will suffice to prove that for every $d \ge \sat(J + L_{p-1}+K)+1$, $\sigma_p$ is surjective on the degree-$d$ components. So let $g_p \in (J+L_p)\cap K$ be homogeneous of degree $d$. Then we can write $g_p = g_{p-1} + f_p h_p$, where $g_{p-1} \in J+L_{p-1}$ and $h_p$ is homogeneous of degree $d-1$. As $g_p \in K$, it follows that $f_p h_p \in J+L_{p-1}+K$. Since the degree of $h_p$ is at least $\sat(J+L_{p-1}+K)$, and since, being general, $f_p$ is almost regular on $S/(J+L_{p-1}+K)$ (that is, $f_p$ is a non-zero divisor of $S/(J+L_{p-1}+K)^{\sat}$), we infer $h_p \in J+L_{p-1}+K$. So we can write $h_p = h_{p-1} + h_p'$, where $h_{p-1} \in J+L_{p-1}$ and $h_p' \in K$. Substituting in the original expression for $g_p$, we obtain 
\begin{align*}
g_p =g_{p-1} + f_p h_{p-1}+f_p h_p'.
\end{align*} As both $g_{p-1}$ and $h_{p-1}$ belong to $J+L_{p-1}$, we have 
\begin{align*}
g_{p-1}' := g_{p-1} + f_p h_{p-1} \in J+L_{p-1}. 
\end{align*} As both $g_p$ and $h_p'$ belong to $K$, we in fact have 
\begin{align*}
g_{p-1}' \in (J+L_{p-1}) \cap K. 
\end{align*}
Finally, as $f_p h_p' \in L_p K \subseteq (J+L_p)K$, we have  
\begin{align*}
g_p + (J+L_p)K = g_{p-1} + f_p h_{p-1}+ f_p h_p'+(J+L_p)K = g_{p-1}' + (J+L_p)K.
\end{align*} This proves that $\sigma_p$ is surjective, and hence that $\sigma$ is surjective at all degrees in the claim. 

As the $f_p$'s are general, applying $p$ times Corollary 1.3 in \cite{ConcaHerzog2003}, gives that for any $p$ 
\begin{align*}
\sat(J+L_p+K) \le \reg(J+K). 
\end{align*} Hence $\sigma$ is surjective on the degree-$d$ components for $d \ge \reg(J+K)+1$. From the commutative diagram, it follows that for such $d$'s
\begin{align*}
\left[J\cap L_q +K\right]_d &= \left[(J+K) \cap (L_q+K) \right]_d. 
\end{align*} That is, eventually the ideal $J \cap L_q +K$ agrees with the ideal $(J+K) \cap (L_q+K)$, which proves that
\begin{align*}
(J\cap L_q +K)^{\sat} = \big((J+K) \cap (L_q+K) \big)^{\sat} = (J+K)^{\sat} \cap (L_q+K)^{\sat}. 
\end{align*} With that, the stated upper bound on $\sat(J \cap L_q+K)$ is clear. 
\end{proof}

With the $f_{i,q}$'s general linear forms of $S$ as in \S \ref{subsection:Returning to S}, we have 
\[
\bigcap_{\substack{\varnothing\ne A\subseteq[k']\\(c-1)|A|<n}}
\left(x_0,f_{i,q}: \, i\in A,\ 1\le q\le c-1\right)^{|A|}=\left(\prod_{i=1}^{k'}(x_0,f_{i,1},\ldots,f_{i,c-1})\right)^{\sat},
\] which follows from an identical statement as that of Lemma~\ref{lem:J0-primary-decomposition} with the $\ell_{i,q}$'s replaced by the $f_{i,q}$'s (proved in the same way). Hence 
\[
Q = \left(\prod_{1\le i \le k'}(x_0,L'_i)\right)^{\sat}\cap \left(\bigcap_{k'<i\le k} L_i\right),
\] where $L_i'=(f_{i,1},\ldots,f_{i,c-1})$ and $L_i=(f_{i,1},\ldots,f_{i,c})$. For $1\le q\le k'$ we define
\begin{align*}
A_{q,k'} & := \bigcap_{\substack{T\subseteq[k']\\|T|=q}}\left((x_0)+\sum_{i\in T}L_i'\right) = \bigcap_{1 \le \alpha_1 <\cdots <\alpha_{q} \le k'} (x_0,L_{\alpha_1}',\dots,L_{\alpha_q}'), \\
B_{q,k'} & := \bigcap_{q\le q' \le k'} A_{q',k'}^{(q'-q+1)}=\bigcap_{q\le q'\le k'}
\bigcap_{1\le\alpha_1<\cdots<\alpha_{q'}\le k'}
\big(x_0,L_{\alpha_1}',\ldots,L_{\alpha_{q'}}'\big)^{q'-q+1},
\end{align*} where $A_{q',k'}^{(q'-q+1)}$ is the $(q'-q+1)$th symbolic power of $A_{q',k'}$, and for the last equality we have used that for radical ideals the symbolic power commutes with intersection, and that symbolic and ordinary powers coincide for ideals of linear forms. We further set $A_{q,k'}=B_{q,k'}=S$ for $q>k'$, and $\overline{I}  = \big(I+(x_0)\big) / (x_0)$ for any ideal $I$ of $S$. 

\begin{lemma} \label{lem:A-i-th-colon-bar}
For $1\le q \le k'$, we have $\overline{B}_{q,k'}=\overline{A}_{q,k'} \cap \overline{\mf}^{k'-q+1}.$
\end{lemma}
\begin{proof}
For any $1\le q\le k'$, Proposition~\ref{prp:generalized-star-primary-decomposition} gives

\begin{align*}
B_{q,k'} &= \sum_{T\subseteq[k'], |T|=k'-q+1}
\left(\prod_{i\in T}(x_0,L_i')\right), \quad \text{and so} \\
\overline{B}_{q,k'} &=\sum_{T\subseteq[k'], |T|=k'-q+1} \left(\prod_{i\in T}\overline{L}_i'\right).
\end{align*} Applying Corollary~\ref{cor:linearly-general-star-saturation} to $\overline{L}_1',\ldots,\overline{L}_{k'}'$ yields
\[
\overline{B}_{q,k'}
=\bigcap_{T\subseteq[k'], |T|=q}
\bigg(\sum_{i\in T}\overline{L}_i'\bigg)\cap \overline{\mf}^{k'-q+1}=\overline{A}_{q,k'}\cap \overline{\mf}^{k'-q+1},
\]
where the last equality is due to $A_{q,k'}$ being an intersection of ideals that contain $x_0$.
\end{proof}

We are now ready for the main technical result of this section:

\begin{lemma} \label{lem:trace of residual}
For $q\ge 1$, we have
$\left(\overline{Q:x_0^{q-1}}\right)^{\sat} = 
\overline{A}_{q,k'} \cap \overline{L}_{k'+1} \cap \cdots \cap \overline{L}_{k}.$
\end{lemma}
\begin{proof}
Proposition~\ref{prp:primary decomposition} and the definition of $B_{1,k'}$ give
\[
\prod_{1\le i \le k'}(x_0,L'_i)=
\bigcap_{1\le q\le k'}
\bigcap_{1\le\alpha_1<\cdots<\alpha_q\le k'}
\big(x_0,L_{\alpha_1}',\ldots,L_{\alpha_q}'\big)^q =
B_{1,k'}.
\] Therefore, the above expression of $Q$ can be rewritten as
\[
Q=(B_{1,k'})^{\sat}\cap L_{k'+1}\cap\cdots\cap L_k.
\] Using the fact that colon commutes with intersections and that either the generators of $(x_0,L_{\alpha_1}',\ldots,L_{\alpha_q}')$ form a regular sequence or $(x_0,L_{\alpha_1}',\ldots,L_{\alpha_q}') = \mathfrak{m}$, we obtain for any $q \ge 1$ \[B_{q,k'}=B_{1,k'}:x_0^{q-1}.\] Since $x_0\notin L_i$ for $k'<i\le k$, this gives
\[
Q:x_0^{q-1}=\big(B_{q,k'}\big)^{\sat}\cap L_{k'+1}\cap\cdots\cap L_k.
\]
Apply Lemma \ref{lem:JKLc} with $J=B_{q,k'}$, $K=(x_0)$ and $L_c=L_{k'+1}$ to get
\begin{align*}
\big(B_{q,k'}+(x_0)\big)^{\sat}\cap\big(L_{k'+1}+(x_0)\big)
=\big(B_{q,k'}\cap L_{k'+1}+(x_0)\big)^{\sat}.
\end{align*}
Apply Lemma \ref{lem:JKLc} again with $J=B_{q,k'}\cap L_{k'+1}$, $K=(x_0)$ and $L_c=L_{k'+2}$ to get
\begin{align*}
&\big((B_{q,k'})^{\sat} \cap L_{k'+1}\cap L_{k'+2}+(x_0)\big)^{\sat} \\
& =\big(B_{q,k'}\cap L_{k'+1}\cap L_{k'+2}+(x_0)\big)^{\sat} \\
& = \big(B_{q,k'}\cap L_{k'+1}+(x_0)\big)^{\sat}
\cap\big(L_{k'+2}+(x_0)\big)\\
&=\big(B_{q,k'}+(x_0)\big)^{\sat}
\cap\big(L_{k'+1}+(x_0)\big)\cap\big(L_{k'+2}+(x_0)\big).
\end{align*}
Continuing inductively, we obtain
\begin{align*}
\left(\overline{Q:x_0^{q-1}}\right)^{\sat}
=\left(\overline{B}_{q,k'}\right)^{\sat}
\cap\overline{L}_{k'+1}\cap\cdots\cap\overline{L}_k.
\end{align*}
Now, if $q \le k'$ the statement follows by invoking Lemma~\ref{lem:A-i-th-colon-bar}, and otherwise it follows from our convention $A_{q,k'}=B_{q,k'}=S$ for $q> k'$.
\end{proof}

\subsection{Bounding the regularity of traces of residuals} \label{subsection:BoundingTracesResiduals}

In this section we bound the regularity of the ideal $\Big(\overline{Q:x_0^{q-1}}\Big)^{\sat}$, which is the last ingredient needed to prove Theorem \ref{thm:main_k'}, and thus Theorem \ref{thm:main} (\S \ref{subsection:Reduction}). For this, we first need to control the regularity of $\overline{A}_{q,k'}$. Recall from \S \ref{subsection:induction-hypothesis} that $n>c \ge 2$ and $j>1$.

\begin{lemma} \label{lem:reg(A)}
For any $q \ge 1$ we have 
\[\reg\big(\overline{A}_{q,k'}\big) \le \binom{n+c-5}{c-2} \, j.\]
\end{lemma}
\begin{proof}
Applying Proposition~\ref{prp:generalized-star-regularity} to the ideal $\overline{A}_{q,k'} = 
\bigcap_{T\subseteq[k'], |T|=q} \bigg(\sum_{i\in T}\overline{L}_i'\bigg)$ gives
\[\reg\big(\overline{A}_{q,k'}\big) \le \reg\left(\bigcap_{i \in [k']} \overline{L}_i'\right).\] On the other hand, the induction hypothesis $\mathcal{R}_{j,c-1,n-1}$ (\S \ref{subsection:induction-hypothesis}) gives 
\[
\reg\left(\bigcap_{i \in [k']} \overline{L_i'}\right) \le \binom{n+c-5}{c-2}j. \qedhere
\]
\end{proof}

We can now control the regularity of $\Big(\overline{Q:x_0^{q-1}}\Big)^{\sat}$.

\begin{lemma} \label{lem:reg-Q}
For $q\ge 1$, we have 
\begin{align*}
\reg \left(\Big(\overline{Q:x_0^{q-1}}\Big)^{\sat}\right) \le \binom{n+c-5}{c-2} \, j+\binom{n+c-4}{c-1} \, (j-1).
\end{align*}
\end{lemma} 
\begin{proof}
By Lemma \ref{lem:trace of residual},
\begin{align*}
\Big(\overline{Q:x_0^{q-1}}\Big)^{\sat}
=\overline{A}_{q,k'}\cap\overline{L_{k'+1}}
\cap
\cdots
\cap
\overline{L_k}.
\end{align*}
As the ideal $\bigcap_{k'<i\le k}\overline{L}_i$ is in general coordinates with respect to the ideal $\overline{A}_{q,k'}$, Proposition 2.9 in \cite{caviglia2016hilbert} asserts that the module
\begin{align*}
{\Tor}_1^{\overline{S}}
\left(
\frac{\overline{S}}{\overline{A}_{q,k'}},
\frac{\overline{S}}{\bigcap_{k'<i\le k}\overline{L}_i}
\right)
\end{align*}
has finite length. Corollary 1.3 in \cite{EHU} yields
\begin{align*}
\reg\left(\frac{\overline{S}}{\overline{A}_{q,k'}+\bigcap_{k'<i\le k}\overline{L}_i}\right) &\le\reg\left(\frac{\overline{S}}{\overline{A}_{q,k'}}\right)
+\reg\left(\frac{\overline{S}}{\bigcap_{k'<i\le k}\overline{L}_i}\right)\\
&=\reg(\overline{A}_{q,k'})
+\reg\left(\bigcap_{k'<i\le k}\overline{L}_i\right)-2.
\end{align*}
Hence, the regularity lemma and the short exact sequence
\begin{align*}
0\longrightarrow\frac{\overline{S}}{\left(\overline{Q:x_0^{q-1}}\right)^{\sat}}
\longrightarrow\frac{\overline{S}}{\overline{A}_{q,k'}}
\oplus\frac{\overline{S}}{\bigcap_{k'<i\le k}\overline{L}_i}
\longrightarrow\frac{\overline{S}}{\overline{A}_{q,k'}+\bigcap_{k'<i\le k}\overline{L}_i}
\longrightarrow0,
\end{align*}
together with the above inequality, give
\begin{align*}
\reg\left(\left(\overline{Q:x_0^{q-1}}\right)^{\sat}\right)
\le\reg(\overline{A}_{q,k'})
+\reg\left(\bigcap_{k'<i\le k}\overline{L}_i\right).
\end{align*} Applying Lemma \ref{lem:reg(A)}, gives
\begin{align*}
\reg(\overline{A}_{q,k'})
\le \binom{n+c-5}{c-2} \, j.
\end{align*} As $k-k'=\binom{j+c-1}{c}-\binom{j+c-2}{c-1}=\binom{j+c-2}{c}$
and $n>2, \, j>1$, the induction hypothesis $\mathcal{R}_{j-1,c,n-1}$ (\S \ref{subsection:induction-hypothesis}) gives
\begin{align*}
\reg\left(\bigcap_{k'<i\le k}\overline{L}_i\right)
\le\binom{n+c-4}{c-1}(j-1). \qedhere
\end{align*} 
\end{proof}

\subsection{Bounding the regularity of $Q$}

Recall from \S \ref{subsection:Returning to S} that $\reg(I_X) \le \reg(Q)$. Hence
we finish the proof of Theorem \ref{thm:main_k'} (and thus of Theorem \ref{thm:main}; see \S \ref{subsection:Reduction}) by proving:

\begin{lemma}
We have $\reg(Q) \le \binom{n+c-3}{c-1} \, j$.
\end{lemma}
\begin{proof}
Let $h$ be the largest integer such that $h(c-1)\le n-1$. For any $1\le q\le h$ we have a short exact sequence of graded $S$-modules
\[
0\longrightarrow \big(Q:x_0^q\big)(-1)\stackrel{x_0}{\longrightarrow}Q:x_0^{q-1}\longrightarrow\overline{Q:x_0^{q-1}}\longrightarrow0.
\] This induces an exact sequence on graded components of local cohomology modules
\[
\big[H_{\mf}^i\big(Q:x_0^q\big)\big]_{d-1}\longrightarrow \big[H_{\mf}^i\big(Q:x_0^{q-1}\big)\big]_d\longrightarrow \big[H_{\mf}^i\Big(\overline{Q:x_0^{q-1}}\Big)\big]_d.
\]
As $Q$ is saturated, so is $Q:x_0^{q-1}$, so that
\begin{align*}
\reg\big(Q:x_0^{q-1}\big)
&\le\max_{i\ge2}\left\{a_i\big(Q:x_0^q\big)+i+1,\ a_i\Big(\overline{Q:x_0^{q-1}}\Big)+i\right\}\\
&=\max_{i\ge2}\left\{a_i\big(Q:x_0^q\big)+i+1,\ a_i\left(\Big(\overline{Q:x_0^{q-1}}\Big)^{\sat}\right)+i\right\},
\end{align*} where for a finitely generated graded $S$-module $M$ we set
\[
a_i(M)=\max\left\{d:\big[H_{\mf}^i(M)\big]_d\neq0\right\}.
\] As a consequence, for every $1\le q\le h$, we have
\[
\reg\big(Q:x_0^{q-1}\big) \le \max \left\{ \reg \big(Q:x_0^q\big)+1,\ \reg \left(\Big(\overline{Q:x_0^{q-1}}\Big)^{\sat}\right)\right\}.
\] Combine these $h$ inequalities to get
\[
\reg(Q)\le\max\left\{\reg\big(Q:x_0^h\big)+h,\ \max_{1\le q\le h}\left[\reg\left(\Big(\overline{Q:x_0^{q-1}}\Big)^{\sat}\right)+q-1\right]\right\}.
\]

Inspecting the definitions of $h$ and $B_{h+1,k'}$, one obtains $\big(B_{h+1,k'}\big)^{\sat}=S$. Recalling that $B_{q,k'}=B_{1,k'}:x_0^{q-1}$, we therefore have
\begin{align*}
    Q:x_0^h &= \left(\big(B_{1,k'}\big)^{\sat}\cap L_{k'+1}\cap\cdots\cap L_k\right):x_0^h \\
    &= \big(B_{h+1,k'}\big)^{\sat}\cap L_{k'+1} \cap\cdots\cap L_k \\
    &= L_{k'+1}\cap\cdots\cap L_k,
\end{align*} which is the vanishing ideal of $k-k'=\binom{j+c-2}{c}$ general codimension-$c$ linear spaces in $\PP_\KK^n$. Since $j>1$, the induction hypothesis $\mathcal{R}_{j-1,c,n}$ gives
\[
\reg\big(Q:x_0^h\big)\le\binom{n+c-3}{c-1}(j-1).
\] Moreover, Lemma \ref{lem:reg-Q} asserts that for all $1\le q\le k'$
\[
\reg\left(\Big(\overline{Q:x_0^{q-1}}\Big)^{\sat}\right)\le\binom{n+c-5}{c-2}j+\binom{n+c-4}{c-1}(j-1).
\] 

Putting everything together, we arrive at
\begin{align*}
\reg(Q) \le\max\left\{\binom{n+c-3}{c-1}(j-1)+h, \binom{n+c-5}{c-2}j+\binom{n+c-4}{c-1}(j-1)+h-1\right\} \le\binom{n+c-3}{c-1} \, j,
\end{align*}
where the last inequality follows from
\[
h\le\binom{n+c-3}{c-1},\qquad h-1\le\binom{n+c-4}{c-1},\qquad
\binom{n+c-5}{c-2}+\binom{n+c-4}{c-1}\le\binom{n+c-3}{c-1}. \qedhere
\]
\end{proof}

\bibliography{Hong-Huang-Tsakiris}

\end{document}